\documentclass{article}

\usepackage[T1]{fontenc}
\usepackage{graphicx,amsmath,amssymb,amsfonts,amsthm}
\usepackage{mathtools}
\usepackage{booktabs}
\usepackage[margin=2.5cm]{geometry}
\usepackage{algorithm}
\usepackage{algpseudocode}

\newtheorem{theorem}{Theorem}[section]
\newtheorem{lemma}[theorem]{Lemma}
\newtheorem{proposition}[theorem]{Proposition}

\theoremstyle{definition}
\newtheorem{definition}[theorem]{Definition}
\theoremstyle{remark}
\newtheorem{remark}[theorem]{Remark}
\newtheorem{example}[theorem]{Example}

\DeclareMathOperator{\diag}{diag}
\DeclareMathOperator{\tr}{Tr}

\newcommand{\R}{\mathbb{R}}

\title{A shortlist-and-greedy algorithm for damper placement in vibrational
systems}
\author{
Ivica Naki\'c\thanks{Department of Mathematics, Faculty of Science,
University of Zagreb, Zagreb, Croatia.
E-mail: \texttt{ivica.nakic@math.pmf.unizg.hr}}
\and
Ninoslav Truhar\thanks{Department of Mathematics,
Josip Juraj Strossmayer University of Osijek, Osijek, Croatia.
E-mail: \texttt{ntruhar@mathos.hr}}
}
\date{}

\begin{document}
\maketitle

\begin{abstract}
We consider the simultaneous optimization of the positions and viscosities of
dampers in a vibrational system, minimizing the trace of the solution of an
associated Lyapunov equation.  The problem combines a combinatorial choice of
positions with a continuous optimization of viscosities and is too expensive to
solve exhaustively.

We develop a two-phase algorithm.  The first phase builds a shortlist of
candidate positions by ranking each position through a closed-form formula for
the marginal reduction of the Lyapunov trace under a rank-one damping update,
enriched by a cheap amplitude criterion and compactified using the positions'
coordinates.  The second phase selects dampers from the shortlist by a greedy
procedure based on the same formula, together with a trace-free coherence
heuristic for strings.

We verify the near-submodularity of the optimized reduction numerically, which
supports the classical $1-1/e$ approximation guarantee of the greedy.
Experiments on vibrating strings, a mass--spring truss, and a planar frame with
Rayleigh damping show that the pipeline attains essentially the same reductions
as a direct exhaustive optimization --- the loss is at most $3$ percentage
points on the small systems where exhaustive search is feasible --- and comes
within $1.5$ percentage points of the Tamba\v{c}a--Truhar algorithm on strings,
at a small fraction of the cost and without ever solving a full Lyapunov
equation.
\end{abstract}

\section{Introduction}
\label{sec:introduction}

\paragraph{Motivation.}
The optimal design of damping mechanisms is an important problem
in the analysis and control of mechanical and structural systems.
Damping is introduced to suppress unwanted vibrations, reduce
mechanical energy, and improve the dynamic response of a system.
In many practical applications, however, the number of available
dampers is limited, and their positions and damping coefficients
must be chosen carefully to achieve the desired performance.
Consequently, damping optimization involves not only the
determination of suitable damping parameters but also the
selection of effective damper locations.

\paragraph{Model and criterion.}
A standard mathematical model of a damped vibrational system is
the second-order differential equation
\begin{equation*}
    M\ddot{x}(t)+D\dot{x}(t)+Kx(t)=0,
\end{equation*}
where $M,K\in\mathbb{R}^{n\times n}$ are the mass and stiffness
matrices, respectively, and $D\in\mathbb{R}^{n\times n}$ is the
damping matrix. We consider symmetric positive definite matrices
$M$ and $K$ and a symmetric positive semidefinite damping matrix
$D$. The mechanical energy
\begin{equation*}
    E(t)=\frac12\dot{x}(t)^TM\dot{x}(t)
         +\frac12 x(t)^TKx(t)
\end{equation*}
satisfies
\begin{equation*}
    \frac{d}{dt}E(t)
    =-\dot{x}(t)^TD\dot{x}(t)\leq 0.
\end{equation*}
Thus, the positive semidefiniteness of $D$ ensures that
the mechanical energy is nonincreasing, with the damping matrix
determining the instantaneous energy dissipation, while its
structure and the locations of the dampers influence the decay
rates of the different vibration modes.

\paragraph{Related work.}
The mathematical analysis of damped vibrational systems has a
long history. A comprehensive treatment of their spectral
properties, stability, and damping mechanisms can be found
in~\cite{veselic2011damped}, while classical models of structural
dynamics are presented in~\cite{craig2006fundamentals,Beards1996}.
Different approaches to damping modelling have been investigated,
including generalized proportional damping~\cite{Adhikari2006}
and modal damping models~\cite{Kuzmanovic2012}.
The optimal positioning of dampers has also been studied in
various mechanical configurations, including multibody
systems~\cite{GurgozeMuller1992,Takewaki1998,DymarekDzitkowski2021}.

A fundamental question in damping optimization is the choice
of an appropriate objective function. Depending on the application,
one may seek to minimize the time-integrated energy of free vibrations averaged over a prescribed set of initial conditions, minimize
the average total displacement or the energy associated
with a fixed initial state, suppress selected vibration
modes, reduce the response to external excitation, or
improve the spectral properties of the damped system~\cite{FreitasLancaster1999}.
For homogeneous vibrational systems, a widely used criterion
is the average total energy, which can be expressed through
the trace of the solution of an associated Lyapunov equation.
This approach has been investigated in
\cite{Cox2004,TruharVeselic2009,nakic2013minimization,TambacaTruhar2026}.
The Lyapunov framework provides a convenient mathematical
representation of the energy criterion and allows damping
optimization to be formulated in terms of the system matrices
and damping parameters.

To describe this criterion we work in modal coordinates.  Let $\Phi$ be a
modal matrix with $\Phi^TM\Phi=I$ and $\Phi^TK\Phi=\Omega^2$,
$\Omega=\operatorname{diag}(\omega_1,\ldots,\omega_n)$, where $\omega_j>0$
are the undamped natural frequencies; in these coordinates the total damping
is $\Phi^TD\Phi$, which we split into the prescribed proportional internal
damping $\alpha\Omega$ ($\alpha>0$) and the damping $C$ contributed by the
dampers to be placed.  The resulting first-order state matrix $A(C)$ and the
Lyapunov trace objective $T(C)=\tr X(C)$ used throughout are defined in
Section~\ref{sec:setting}; $T(C)$ measures an integrated quadratic response
of the system, so minimising it gives a Lyapunov-based damping optimization
criterion.

%

Several numerical approaches have been developed to make
Lyapunov-based damping optimization computationally feasible.
Benner, Tomljanovi\'c, and Truhar~\cite{Benner2011}
proposed a dimension-reduction approach for damping
optimization in linear vibrating systems, while their
subsequent work~\cite{Benner2013} addressed the optimal
damping of selected eigenfrequencies.
Further developments include efficient approximations
of the average total energy~\cite{Truhar2017},
low-rank parameter-dependent model reduction
\cite{Beattie2020}, second-order balanced truncation \cite{Chahlaoui2006},
and efficient methods for solving
sequences of parametrized Lyapunov equations
\cite{Palitta2025,SonStykel2017}.
Alternative approaches based on rational interpolation
have also been developed for parameter-dependent
mechanical systems~\cite{Tomljanovic2018}.

Another direction concerns the efficient evaluation of
Lyapunov trace functionals when repeated solutions of
large-scale Lyapunov equations become prohibitively
expensive. In particular, stochastic trace estimation
offers an alternative to explicitly computing the
entire solution matrix. A frequency-domain Hutchinson
estimator for Lyapunov trace functionals with low-rank
parameter dependence is considered
in~\cite{NT2026-hutchinson}.
Such approaches are particularly relevant to damping
optimization, where the objective function must be
evaluated repeatedly for different damping configurations.
Related numerical techniques include low-rank
approximations of Lyapunov solutions and iterative
methods that exploit the structure of the underlying
matrix equations.

A further line of research addresses damping optimization
under sparsity constraints, where only a limited number
of damping devices may be employed. This leads to
optimization problems in which the damping matrix is
parameterized by a relatively large set of admissible
rank-one contributions, while only a small subset is
retained in the final configuration.
A three-phase algorithm for sparse damping optimization
based on a penalized Lyapunov residual is proposed
in~\cite{NT2026-threephase}.
Such formulations are closely related to actuator and
sensor selection problems in control theory, where the
placement of a limited number of control devices is
optimized to improve system performance.
For example, Summers, Cortesi, and Lygeros
\cite{Summers2016} investigated the submodularity
properties of controllability-related placement
criteria, while Tzoumas et al.~\cite{Tzoumas2016}
considered sensor placement using a framework based
on estimation performance.
These studies illustrate how structural properties
of set functions can be exploited to develop
computationally efficient selection algorithms.

Besides the average total energy, other optimization
criteria have been considered.
Damping optimization for mechanical systems subjected
to external forces was investigated in
\cite{Tomljanovic2015,Kuzmanovic2016},
while dimension-reduction techniques for excited
mechanical systems were developed in~\cite{Tomljanovic2023}.
Frequency-dependent objectives and alternative damping
strategies have also been studied, including
frequency-weighted damping optimization
\cite{Jakovcevic2023}, semi-active damping
\cite{Benner2016,PrzybillaDuffBenner2024}, and $H_\infty$-based optimization
\cite{TomljanovicVoigt2020}.

Frequency-domain damping optimization can be formulated
in terms of the transfer function
$H(s)=L^T(s^2M+sD+K)^{-1}B$,
where $B$ and $L$ are the input and output matrices,
respectively.
This framework allows the use of $H_2$- and
$H_\infty$-based criteria and connects damping
optimization with optimal control and model
reduction~\cite{Antoulas2005,GugercinAntoulasBeattie2008}.

These contributions illustrate the variety of damping
optimization criteria and the importance of numerical
methods adapted to the structure of the underlying
mechanical system.

\paragraph{Problem statement and hardness.}
Although the optimization of damping coefficients for
prescribed damper locations has received considerable
attention, the simultaneous determination of damper
positions and viscosities remains computationally
challenging.
The difficulty is particularly pronounced when the
number of available damping locations is large but
only a small number of dampers can be installed.
In this case, the optimization problem combines a
discrete selection of damping locations with a continuous
optimization of the corresponding viscosities.
A direct approach would require examining a large
number of possible damping configurations and solving
a continuous optimization problem for each configuration,
which quickly becomes computationally prohibitive.

More specifically, let
$\mathcal P=\{p_1,\ldots,p_m\}$ be a finite set of admissible damper
positions, each $p\in\mathcal P$ carrying a modal damper vector
$u(p)\in\mathbb R^{n}$.  Selecting a set $P\subseteq\mathcal P$ and
viscosities $\gamma_p\ge0$ gives the damping matrix
\begin{equation*}
    C=\sum_{p\in P}\gamma_p\,u(p)u(p)^{\top},
\end{equation*}
and the placement-and-viscosity problem is
\begin{equation*}
    \min_{\substack{P\subseteq\mathcal P\\ |P|=k}}
    \ \min_{\gamma_p\ge0}
    T(C).
\end{equation*}
Even for moderate $m$ the number of configurations is $\binom{m}{k}$, and
each configuration requires an optimization over the corresponding
viscosities.  The objective is nonconvex in the viscosities, and no exact
polynomial-time algorithm for the problem is known (its complexity status is
open), and we do not attempt an exact solver.  Moreover, all algorithms
available to date incorporate Lyapunov solvers, whose cost with dense direct
solvers is $\mathcal O(n^3)$ per solve.  The algorithm proposed below never
forms or solves a full Lyapunov equation.  Once the modal data $\Omega,\Phi$
and the modal damper vectors are available (for dense matrices their
computation costs $\mathcal O(n^3)$, as for every method working in modal
coordinates), it runs in $\mathcal O(n^{5/2})$ time for $\mathcal O(n)$
feasible positions and $s_0=\mathcal O(\sqrt n)$ traced modes, and apart from
the modal data it stores only the quadrature and the diagonal resolvent data
($\mathcal O(n^{3/2})$), not the full Lyapunov solution.

\paragraph{State of the art.}
To the best of our knowledge only three algorithms address the simultaneous
placement-and-viscosity problem.  Tamba\v{c}a and
Truhar~\cite{TambacaTruhar2026} treat pointwise dampers on a vibrating string
with a Lyapunov framework and gradient-based optimization, giving explicit
gradient formulas, but only for the string.  Ugrica Vukojevi\'c, Goyal, and
Tomljanovi\'c~\cite{Ugrica2026} determine the number, positions, and
viscosities of dampers by a reweighted $\ell_1$-relaxation with pruning, but
the pruning step suffers from a combinatorial explosion.  The three-phase
algorithm of~\cite{NT2026-threephase} also starts from an $\ell_1$-relaxed
formulation and reuses the greedy of the present paper to overcome the
combinatorial issue.  None of these methods guarantees global convergence (at
most convergence to a stationary point), and all of them are substantially more
costly than the method proposed here, since they rely on Lyapunov solvers.
Related placement problems in control are studied by Kanno et
al.~\cite{Kanno2019}, Przybilla et al.~\cite{Przybilla2026}, and
in~\cite{nakic2019mixed}.

\paragraph{Our approach.}
The present paper follows a different approach to the
simultaneous optimization of damping positions and
viscosities.
Rather than optimizing all candidate damping coefficients
simultaneously, we exploit the modal structure of the
vibrational system to identify a relatively small set
of promising damper locations before performing the
final selection.
The central observation is that the contribution of
individual modes to the Lyapunov trace can be analyzed
separately, allowing the effectiveness of a single
damper to be assessed for each selected mode.
This information provides a natural basis for reducing
the number of candidate positions without solving the
full multi-damper optimization problem.


To address this problem, we develop a two-phase algorithm
combining a modal shortlist construction with a greedy
selection procedure.

In the first phase, each admissible damping position
is assessed independently for every selected mode.
For each mode $i\le s_0$ and candidate position
$p\in\mathcal P$ we evaluate the single-damper marginal gain
$f_i(0)-f_i(\gamma)$, where $f_i$ is the per-mode trace of
Section~\ref{sec:setting}, and rank positions by the optimized
single-damper reduction
\begin{equation*}
    r_i(p)=
    f_i(0)
    -
    \inf_{\gamma\geq 0}
    f_i(\gamma).
\end{equation*}
A prescribed number of the highest-ranked positions is retained per mode;
the union is then enriched with the positions of largest weighted mode
amplitude $\sum_{j\le s_0}|u_j(p)|^2/\omega_j$, where $u_j(p)$ denotes
the $j$-th component of the modal damper vector $u(p)$ and nearby positions
are merged using their spatial coordinates.  The result is a shortlist $S$
substantially smaller than $\mathcal P$.

In the second phase, the required number of dampers
is selected from the shortlist using a greedy algorithm.
Starting from the configuration without external dampers,
the algorithm successively adds the candidate that
produces the largest marginal reduction of the optimized
Lyapunov trace.  To express this, let
\begin{equation*}
    F(P)=
    \inf_{\gamma_p\ge0}
    T\bigl(\textstyle\sum_{p\in P}\gamma_p\,u(p)u(p)^{\top}\bigr),
    \qquad
    R(P)=F(\varnothing)-F(P)
\end{equation*}
be the optimized trace and the reduction of a selected set
$P\subseteq S$ (where $S$ is the shortlist).  The greedy starts with
$P_0=\varnothing$ and proceeds according to
\begin{equation*}
    p_{j+1}\in
    \operatorname*{arg\,max}_{p\in S\setminus P_j}
    \bigl[R(P_j\cup\{p\})-R(P_j)\bigr],
    \qquad
    P_{j+1}=P_j\cup\{p_{j+1}\},
\end{equation*}
for $j=0,\ldots,k-1$.  After each selection, the viscosities of the
selected dampers are optimized jointly.

The use of a greedy selection strategy is motivated
by the theory of submodular set-function maximization.
Classical approximation results for monotone submodular
functions under cardinality constraints were established
by Nemhauser, Wolsey, and Fisher~\cite{nemhauser1978analysis},
while a broader treatment of submodular optimization
and its applications can be found in~\cite{krause2014submodular}.

The algorithm has several further properties.  The paper studies several
Phase-2 selection procedures --- a cheap greedy based on the closed-form
marginal-gain formula, and a trace-free coherence shortcut for strings --- and
shows that the greedy is essentially optimal: the numerically verified
near-submodularity supports a guarantee close to the classical $1-1/e$ bound,
and numerically the greedy attains reductions within $3$ percentage points of
the far more expensive exhaustive optimization on the small systems where the
latter is feasible (and within $0.26$ percentage points, with the optimal
positions selected, on a larger truss instance), and within $1.5$ percentage
points of the Tamba\v{c}a--Truhar algorithm on strings, at a small fraction of
the cost --- an excellent ratio of solution quality to computational cost.
Moreover, the viscosities that the greedy computes one damper at a time are
close to optimal in the multi-damper setting (a joint re-optimization improves
the reduction by only $0.1$--$0.3$ percentage points in the experiments of
Section~\ref{sec:greedy_accuracy}), so no expensive joint re-optimization is
needed.  Finally, the cost grows only mildly with the number of dampers $k$:
Newton-based approaches such as~\cite{TambacaTruhar2026} optimise the $k$
viscosities jointly, which is a $k$-dimensional problem whose cost grows with
$k$, whereas our greedy optimises a single viscosity at each step --- always a
one-dimensional problem --- so the viscosity optimisation in each step is
independent of $k$, and the $k$-dependence consists only of the $k$ greedy steps
and the inexpensive low-rank update of the damping matrix.  The approach is modular: it
rests on the closed-form marginal-gain formula, so it extends to any other
criterion for which an analogous formula can be derived (e.g.\ the mixed-control
setting of \cite{nakic2019mixed}), and the formula itself
is likely to be useful beyond the present setting.  Technically, the formula
rests on the Sherman--Morrison--Woodbury structure of a rank-one damping
update, while the precise asymptotics of the single-damper trace as a function
of the viscosity underlie the analysis of Section~\ref{sec:overview} and the
interpolation model of Section~\ref{sec:single_formula}.


\paragraph{Contributions.}
The main contributions of this paper can be summarized
as follows:

\begin{enumerate}

\item
We derive a closed-form formula for the marginal reduction of
the Lyapunov trace under a rank-one damping update
(Proposition~\ref{prop:rankone_marginal_gain}); together with the trace
decomposition of Section~\ref{sec:single_formula}, the single-damper case
expresses each per-mode trace as a rational function of the viscosity whose
only non-explicit part is a bounded skew term.

\item
We build a Phase-1 shortlist that ranks candidate positions by
this per-mode reduction, enriches them with the positions of largest weighted
mode amplitude $\sum_{j\le s_0}|u_j|^2/\omega_j$, and merges nearby positions
using their coordinates, so a large set of feasible positions is reduced to a
small, diverse shortlist.

\item
We build a Phase-2 greedy (greedy-rankone) on the same rank-one
formula, together with a trace-free coherence shortcut for strings, and prove
monotonicity of the reduction while verifying its near-submodularity
numerically, which supports a guarantee close to the classical $1-1/e$
bound.

\item
We report experiments on vibrating strings, a mass--spring truss, and a planar
frame with Rayleigh damping, and validate the pipeline against exhaustive
search and against the Tamba\v{c}a--Truhar algorithm~\cite{TambacaTruhar2026},
showing that it attains essentially the same reductions --- within $3$ percentage
points of exhaustive search on the small systems where it is feasible, and
within $1.5$ percentage points of~\cite{TambacaTruhar2026} on strings --- at a
small fraction of the cost and without ever solving a full Lyapunov equation.

\end{enumerate}

\paragraph{Organization.}
The remainder of the paper is organized as follows.
Section~2 introduces the mathematical model, the
Lyapunov trace criterion, and the damper placement
problem.
Section~3 gives an overview of the two-phase algorithm
and its theoretical motivation (the asymptotics of the
trace, why the shortlist works, and why the greedy works).
Section~4 develops Phase~1 --- the single-damper trace
formula, the rank-one marginal gain formula, and the
shortlist --- and Section~5 develops Phase~2, the greedy
selection variants and the trace-free shortcut.
Section~6 assembles the complete algorithm and discusses
its implementation and cost.
Finally, Section~7 presents numerical experiments on
vibrating strings, a mass--spring truss, and a planar
frame.

\section{Setting of the problem and notation}
\label{sec:setting}

Let $n\in\mathbb{N}$ and let
$\Omega=\diag(\omega_1,\ldots,\omega_n)$ with
$\omega_1,\ldots,\omega_n>0$.  We consider a vibrational system in modal
coordinates, described by the first-order state matrix
\begin{equation}
  \label{eq:A}
  A(C)=\begin{bmatrix}
    0 & \Omega \\ -\Omega & -\alpha\Omega-C
  \end{bmatrix},
  \qquad \alpha>0,
\end{equation}
where $\alpha$ is the (modal) proportional-damping ratio and
$C\in\mathbb{R}^{n\times n}$ is a symmetric positive semidefinite damping
matrix.  The associated solution $X=X(C)$ of the Lyapunov equation
\begin{equation}
  \label{eq:lyap}
  A(C)\,X+X\,A(C)^{\top}=-Z,
  \qquad
  Z=\diag(\tilde Z,\tilde Z),\quad
  \tilde Z=\diag(I_{s_0},0_{n-s_0}),
\end{equation}
exists and is unique, because $A(C)$ is stable ($\alpha>0$ and $C\succeq 0$);
here $s_0\in\{1,\ldots,n\}$ is the number of \emph{traced} (observed) modes.
The quantity of interest is the total trace
\begin{equation}
  \label{eq:T}
  T(C)=\tr X(C).
\end{equation}

Throughout, a \emph{single} damper is a rank-one matrix
$C=\gamma\,u u^{\top}$ with damper vector $u\in\R^{n}$, $u\ne 0$, and scalar
viscosity $\gamma\ge 0$; we then write
\begin{equation}
  \label{eq:Tsingle}
  T(\gamma):=T(\gamma\,u u^{\top}).
\end{equation}
For \emph{multiple} dampers we fix vectors $u_1,\ldots,u_k\in\R^{n}$ and
viscosities $\Gamma=\diag(\gamma_1,\ldots,\gamma_k)$ with $\gamma_a\ge 0$, and
set $U=\bigl[u_1\ \cdots\ u_k\bigr]\in\R^{n\times k}$ and
\begin{equation}
  \label{eq:Cmulti}
  C=U\Gamma U^{\top}=\sum_{a=1}^{k}\gamma_a\,u_a u_a^{\top},
  \qquad
  T(\Gamma):=T(U\Gamma U^{\top}).
\end{equation}
Thus $\gamma$ (lowercase) always denotes the viscosity of a single damper,
while $\Gamma$ (uppercase) denotes the diagonal matrix of $k$ viscosities.
Moreover, for a damper vector $u$ we write $u=(u_1,\ldots,u_n)^{\top}$ for its
components, so that $u_i$ below always denotes the $i$-th \emph{component}
(mode index $i$); the $k$ damper vectors of the multi-damper case are indexed
by the letters $a,b,c$ and written $u_a$, and $u_{a,i}$ denotes the $i$-th
component of the $a$-th damper.

By linearity of the Lyapunov equation in the right-hand side,
\begin{equation}
  \label{eq:Tsum}
  T(\gamma)=\sum_{i=1}^{s_0}f_i(\gamma),
  \qquad
  f_i(\gamma)=\tr X_i(\gamma),
\end{equation}
where $X_i(\gamma)$ solves \eqref{eq:lyap} with
$Z=\diag(e_ie_i^{\top},e_ie_i^{\top})$ and $C=\gamma uu^{\top}$ (and
analogously for $T(\Gamma)$).  The solution of \eqref{eq:lyap} admits the
frequency-domain representation (Veseli\'c
\cite[Theorem~21.5]{veselic2011damped})
\begin{equation}
  \label{eq:resolvent_trace}
  T(C)=\frac{1}{2\pi}\int_{-\infty}^{\infty}
  \tr\bigl(R(\omega)\,Z\,R(\omega)^*\bigr)\,\mathrm{d}\omega,
  \qquad
  R(\omega)=\bigl(i\omega I-A(C)\bigr)^{-1}.
\end{equation}

\emph{Problem statement.}  Given a finite set of feasible damper positions
$\mathcal P$ (each position $p\in\mathcal P$ carrying a damper vector
$u(p)\in\R^{n}$), a budget of $k$ dampers, and the traced modes $s_0$, find a
subset $P\subseteq\mathcal P$ with $|P|=k$ and viscosities
$\Gamma=\diag(\gamma_1,\ldots,\gamma_k)$ that minimise the total trace
$T(\Gamma)$.

\section{Overview of the algorithm and its motivation}
\label{sec:overview}

The problem of Section~\ref{sec:setting} is a combinatorial optimisation over
subsets of positions, coupled to a continuous optimisation over the
viscosities: even for a fixed subset $P$ of $k$ positions one has to minimise
$T(\Gamma)$ over $\gamma_1,\ldots,\gamma_k\ge 0$.  Directly evaluating
$T(\Gamma)$ for every candidate subset is therefore prohibitively expensive.
We organise the computation into two phases.

\subsection{The two phases}

\emph{Phase 1 (shortlist).}  For each traced mode $i=1,\ldots,s_0$ we rank all
feasible positions $p\in\mathcal P$ by the maximal reduction
\[
r_i(p)=f_i(0)-\min_{\gamma\ge 0}f_i(\gamma)
\]
that a \emph{single} damper at $p$ achieves on the single-component trace
$f_i(\gamma)$.  We keep, for each mode $i$, the $t$ positions with the largest
$r_i(p)$ (so $t$ is the number of positions kept \emph{per mode}), and form the
union
\[
S=\bigcup_{i=1}^{s_0}\{\text{$t$ best positions for mode }i\}.
\]
Finally we \emph{enrich} the union with the positions of largest weighted mode
amplitude $\sum_{j\le s_0}|u_j(p)|^2/\omega_j$, and then \emph{compactify} the
result: positions that are close to each other (in a suitable sense, made
precise in Section~\ref{sec:implementation_details}) are merged into a single
representative, so that the shortlist contains no near-duplicates.  The
resulting set $S$ is the \emph{shortlist}.  This is a one-damper, one-mode
computation, which is cheap (Section~\ref{sec:phase1}).
The intuition, made precise in Section~\ref{sec:phase1_motivation}, is that
every traced mode $i$ must be reduced well by at least one damper of a good
$k$-damper configuration, because otherwise mode $i$ remains essentially
undamped (Lemma~\ref{lem:covering}); the per-mode top positions supply such
dampers for every mode.

\emph{Phase 2 (selection).}  Given the shortlist $S$ (typically of size
$m\ll|\mathcal P|$), select the $k$ dampers.  Exhaustive search costs
$\binom{m}{k}$ evaluations of $T(\Gamma)$, each a $k$-parameter minimisation.
Instead we select greedily: at each step add the candidate with the largest
\emph{marginal gain}
\[
\Delta(P;x)=R(P\cup\{x\})-R(P),
\qquad
R(P)=T(0)-\min_{\Gamma\ge 0}T_P(\Gamma),
\]
where $T_P(\Gamma)$ is the total trace with dampers at $P$.  The motivation for
greedy is given in Section~\ref{sec:phase2_motivation}: the reduction $R$ is
monotone and (approximately) submodular, so greedy carries a guarantee close to
the classical $1-1/e$ bound.

Both phases are explained in detail in Sections~\ref{sec:phase1} and
\ref{sec:phase2}; the complete algorithms and their implementation are in
Section~\ref{sec:algorithms}, and the numerical experiments in
Section~\ref{sec:experiments}.

\emph{Relation to an alternative, optimization-based approach.}  A different
route to the same problem is developed in the companion paper
\cite{NT2026-threephase}: there the dampers are selected by minimising a
\emph{penalized Lyapunov residual} --- an $L^1$-regularised trace objective
over $X\succeq0$ and $\gamma\ge0$ --- by a three-phase algorithm consisting of
a continuation on the penalized formulation, an exact polish on the eliminated
(Lyapunov) formulation, and a cardinality step that reuses the rank-one greedy
of Section~\ref{sec:greedy_rankone} as its pruning.  The two approaches are
complementary: the shortlist of Phase~1 fixes the fine-grid failure of the
$L^1$ penalty (it clusters the near-duplicate positions that the penalty cannot
distinguish), while the penalized/eliminated solver of \cite{NT2026-threephase}
solves the joint problem exactly and provides an optimality certificate via the
KKT system of the eliminated formulation.

\subsection{Asymptotics of the trace}
\label{sec:asymptotics}

Several arguments below rely on two asymptotic facts about the trace as the
viscosity tends to infinity, which we collect here (the single-damper case is
the relevant one; for $k$ dampers the statements are used componentwise).
Throughout this subsection $C=\gamma uu^{\top}$ for a single damper $u$, and
$X(\gamma)$ solves \eqref{eq:lyap} with $A(\gamma)$ from \eqref{eq:A}.

\begin{theorem}
\label{thm:asympt1}
If $u_i\ne 0$ for at least one traced mode $i\in\{1,\ldots,s_0\}$, then
$\tr(X(\gamma))\to\infty$ as $\gamma\to\infty$.  If $u_i=0$ for all
$i=1,\ldots,s_0$, then
\[
\tr(X(\gamma))=\Bigl(\frac{2}{\alpha}+\frac{\alpha}{2}\Bigr)
\sum_{i=1}^{s_0}\frac{1}{\omega_i}
\qquad\text{for all }\gamma\ge 0.
\]
\end{theorem}

\begin{proof}
Write $Z_i=e_ie_i^{\top}$, so that $X(\gamma)=X_1(\gamma)+\cdots+X_{s_0}(\gamma)$,
where $X_i(\gamma)$ solves \eqref{eq:lyap} with
$Z=\diag(Z_i,Z_i)$ and $C=\gamma uu^{\top}$.

For the first claim, \cite[eqs.\ (22)--(23)]{nakic2019mixed} (see also
\cite[eqs.\ (23)--(24)]{nakic2013minimization}), applied to the single
component $i$, gives
\[
\tr(X_i(\gamma))
=\frac{2}{\alpha\omega_i+\gamma u_i^2}
+\frac{\alpha\omega_i+\gamma u_i^2}{2\omega_i^2}+g_i(\gamma),
\qquad g_i(\gamma)\ge 0\ \text{for all }\gamma\ge 0,
\]
i.e.\ the diagonal damping $\gamma u_i^2e_ie_i^{\top}$ captures the leading
behaviour and the nonnegative remainder $g_i(\gamma)\ge 0$ collects the effect
of the off-diagonal coupling.  Summing over $i=1,\ldots,s_0$ and dropping the
nonnegative remainders gives the lower bound
\begin{equation}
  \label{eq:diag_is_the_best}
  \tr(X(\gamma))\ge
  \sum_{i=1}^{s_0}
  \Bigl(\frac{2}{\alpha\omega_i+\gamma u_i^2}
  +\frac{\alpha\omega_i+\gamma u_i^2}{2\omega_i^2}\Bigr),
\end{equation}
and if $u_i\ne0$ for some $i\le s_0$ the corresponding term
$(\alpha\omega_i+\gamma u_i^2)/(2\omega_i^2)$ diverges linearly in $\gamma$, so
the right-hand side, and hence $\tr(X(\gamma))$, tends to $\infty$.  This proves
the first claim.

For the second claim assume $u_i=0$ for all $i\le s_0$.  Then for each such
mode $i$ the $i$-th row and column of $C=\gamma uu^{\top}$ vanish
($C_{ij}=\gamma u_iu_j=0$ for all $j$), so mode $i$ decouples from all other
modes.  Since the trace is invariant under orthogonal (in particular
permutation) transformations, $\tr(X_i(\gamma))=\tr(\hat X_i(\gamma))$, where
$\hat X_i(\gamma)$ solves the Lyapunov equation conjugated by the permutation
$P$ that brings the two coordinates of mode $i$ (rows $i$ and $n+i$) into the
leading $2\times2$ block.  Because the $i$-th row and column of $C$ vanish, the
conjugated state matrix is block-diagonal,
\[
PA(\gamma)P^{\top}=\diag\bigl(A_1,A_2(\gamma)\bigr),
\qquad
A_1=\begin{bmatrix}0&\omega_i\\-\omega_i&-\alpha\omega_i\end{bmatrix},
\]
where $A_2(\gamma)$ acts on the remaining $n-1$ modes.  The Lyapunov equation
splits accordingly, and the leading block solves
$A_1\hat X_{11}+\hat X_{11}A_1^{\top}=-\diag(1,1)$ (the right-hand side
$\diag(Z_i,Z_i)$ carries a $1$ on each of the two coordinates $i$ and $n+i$, so
after the permutation both $1$'s lie in the leading block).  Solving this
$2\times2$ Lyapunov equation explicitly gives
$\tr(\hat X_{11})=\frac{2}{\alpha\omega_i}+\frac{\alpha}{2\omega_i}$, and the
remaining blocks contribute nothing to the trace of component $i$; hence
\[
\tr(X_i(\gamma))=\frac{2}{\alpha\omega_i}+\frac{\alpha}{2\omega_i}
\qquad\text{for all }\gamma\ge 0.
\]
Applying this to each $i=1,\ldots,s_0$ and summing yields the stated formula.
\end{proof}

\begin{theorem}
\label{thm:asympt2}
Let $C\succeq 0$, let the damping be of the form $\gamma C$ with $\gamma\ge0$,
write $D(\gamma)=\alpha\Omega+\gamma C$, and partition $X(\gamma)$ into the
$n\times n$ blocks $X_{11},X_{12},X_{22}$ as in \eqref{eq:Xblocks}.  Then:
\begin{enumerate}
\item $\tr\bigl(D(\gamma)X_{22}(\gamma)\bigr)=s_0$, hence
$\tr X_{22}(\gamma)\le s_0/(\alpha\omega_{\min})$ for all $\gamma\ge0$, where
$\omega_{\min}=\min_j\omega_j$;
\item $\tr(X(\gamma))=\mathcal O(\gamma)$ as $\gamma\to\infty$; in particular
$\displaystyle\lim_{\gamma\to\infty}\gamma^{-2}\tr(X(\gamma))=0$;
\item the entries of $X(\gamma)$ are rational functions of $\gamma$ without
poles in $[0,\infty)$, and $X_{12}(\gamma)$ is bounded on $[0,\infty)$.
\end{enumerate}
\end{theorem}

\begin{proof}
Since $Z\succeq0$ and $A(\gamma)$ is stable, $X(\gamma)\succeq0$; in particular
$X_{11},X_{22}\succeq0$ and
$|x^{\top}X_{12}y|\le(x^{\top}X_{11}x)^{1/2}(y^{\top}X_{22}y)^{1/2}$ for all
$x,y\in\R^n$ (the \emph{block inequality}).  We suppress the argument $\gamma$.
The $(1,1)$, $(2,2)$ and $(1,2)$ blocks of \eqref{eq:lyap} read
\begin{gather*}
\Omega X_{12}^{\top}+X_{12}\Omega=-\tilde Z,\qquad
-\Omega X_{12}-X_{12}^{\top}\Omega-DX_{22}-X_{22}D=-\tilde Z,\\
\Omega X_{22}-X_{11}\Omega-X_{12}D=0 .
\end{gather*}

Part 1.  Taking traces in the first two identities gives
$2\tr(X_{12}\Omega)=-s_0$ and $-2\tr(\Omega X_{12})-2\tr(DX_{22})=-s_0$, hence
$\tr(DX_{22})=s_0$.  Since $D\succeq\alpha\omega_{\min}I$ and $X_{22}\succeq0$,
$\tr(DX_{22})=\tr(X_{22}^{1/2}DX_{22}^{1/2})\ge\alpha\omega_{\min}\tr X_{22}$.
Moreover $\gamma\tr(CX_{22})\le\tr(DX_{22})=s_0$, because
$\alpha\tr(\Omega X_{22})\ge0$.

Part 2.  The third identity gives
$X_{11}=\Omega X_{22}\Omega^{-1}-X_{12}D\Omega^{-1}$, so
\[
\tr X_{11}=\tr X_{22}-\alpha\tr X_{12}-\gamma\tr(X_{12}C\Omega^{-1}).
\]
Put $\tau=\tr X_{11}$ and $\eta=s_0/(\alpha\omega_{\min})$, and note that
$X_{11}\preceq\tau I$.  By the block inequality,
$|\tr X_{12}|\le\sum_j(X_{11})_{jj}^{1/2}(X_{22})_{jj}^{1/2}\le(\tau\eta)^{1/2}$.
Write $C=\tilde C\tilde C^{\top}$ and let $c_l$ be the columns of $\tilde C$;
then $\tr(X_{12}C\Omega^{-1})=\sum_l(\Omega^{-1}c_l)^{\top}X_{12}c_l$, and the
block inequality, the Cauchy--Schwarz inequality and Part~1 give
\[
\gamma\,\bigl|\tr(X_{12}C\Omega^{-1})\bigr|
\le\gamma\,\tau^{1/2}\,\|\Omega^{-1}\tilde C\|_F\,\tr(CX_{22})^{1/2}
\le\kappa\,\gamma^{1/2}\tau^{1/2},
\qquad\kappa=s_0^{1/2}\|\Omega^{-1}\tilde C\|_F .
\]
Hence $\tau\le\eta+(\alpha\eta^{1/2}+\kappa\gamma^{1/2})\tau^{1/2}$, which
gives $\tau^{1/2}\le(1+\alpha)\eta^{1/2}+\kappa\gamma^{1/2}$ and therefore
\[
\tr X(\gamma)=\tau+\tr X_{22}
\le\bigl((1+\alpha)\eta^{1/2}+\kappa\gamma^{1/2}\bigr)^2+\eta
=\mathcal O(\gamma).
\]

Part 3.  $X(\gamma)$ is the unique solution of the linear system
$(I\otimes A(\gamma)+A(\gamma)\otimes I)\operatorname{vec}X=-\operatorname{vec}Z$,
whose matrix is affine in $\gamma$ and non-singular for every $\gamma\ge0$; by
Cramer's rule the entries of $X(\gamma)$ are rational functions whose common
denominator does not vanish on $[0,\infty)$.  By the block inequality and
Parts~1--2, $|(X_{12})_{jl}|\le(\tau\eta)^{1/2}=\mathcal O(\gamma^{1/2})$.  A
rational function that is $\mathcal O(\gamma^{1/2})$ as $\gamma\to\infty$ has
a numerator of degree at most that of its denominator, hence a finite limit at
infinity; having no poles in $[0,\infty)$, it is bounded there.
\end{proof}

\begin{remark}
\label{rem:ratfun}
Since $\gamma\mapsto\tr(X(\gamma))$ is a rational function
(Theorem~\ref{thm:asympt2}), Theorems~\ref{thm:asympt1} and \ref{thm:asympt2}
imply: for a single damper $C=\gamma uu^{\top}$ with $u_i\ne0$ (i.e.\
$C_{ii}>0$) for at least one $i\le s_0$, $\tr(X(\gamma))=p(\gamma)/q(\gamma)$ with
polynomials $p,q$ such that $\deg p=\deg q+1$; moreover $q(0)\ne0$.
\end{remark}

\subsection{Why the shortlist works (Phase 1)}
\label{sec:phase1_motivation}

We collect the observations that explain the shortlist of
Phase~1.  Throughout, $f_i(\gamma)$ is the single-component trace of
\eqref{eq:Tsum} for a single damper $u$ and a traced mode $i$.

\begin{lemma}
\label{lem:coupling}
For a single damper $u$ and a single traced mode $i$:
\begin{enumerate}
\item $f_i(\gamma)=f_i(0)$ for all $\gamma\ge 0$ if and only if $u_i=0$.
\item $\displaystyle f_i'(0)=-u_i^2\Bigl(\frac{2}{\alpha^2}-\frac12\Bigr)\frac{1}{\omega_i^2}$.
\end{enumerate}
\end{lemma}

\begin{proof}
Part 1.  If $u_i=0$, then the $i$-th row and column of $C=\gamma uu^{\top}$
vanish, so by Theorem~\ref{thm:asympt1} mode $i$ decouples and
$f_i(\gamma)=f_i(0)$ for all $\gamma$.  Conversely, if $u_i\ne 0$, then
Theorem~\ref{thm:asympt1} gives $f_i(\gamma)\to\infty$ as $\gamma\to\infty$,
so $f_i$ is not constant.

Part 2.  We use the exact single-damper trace formula
\eqref{eq:trXv} of Section~\ref{sec:single_formula}; its derivation is
deferred to that section, but the formula itself is needed here.  It reads
\begin{equation}
\label{eq:trXv_ref}
f_i(\gamma)
=\frac{2}{\alpha\omega_i}
-\frac{2\gamma}{\alpha^2+\alpha\gamma\,u^{\top}\Omega^{-1}u}
  \,\frac{u_i^2}{\omega_i^2}
+\frac{\alpha}{2\omega_i}
+\frac{\gamma u_i^2}{2\omega_i^2}
+\frac{\gamma}{\alpha^2+\alpha\gamma\,u^{\top}\Omega^{-1}u}\,
  u^{\top}S(\gamma)\Omega^{-2}u ,
\end{equation}
where $S(\gamma)=2X_{12}(\gamma)\Omega+\tilde Z$ with
$\tilde Z=e_ie_i^{\top}$, and $X_{12}(\gamma)$ is the $(1,2)$ block of
$X(\gamma)$.  We first note that
\begin{equation}
  \label{eq:Szero}
  S(0)=0 .
\end{equation}
Indeed, at $\gamma=0$ the damping $\alpha\Omega$ is diagonal, so (as in the
proof of Theorem~\ref{thm:asympt1}) the Lyapunov equation \eqref{eq:lyap}
decouples into independent $2\times2$ equations, one per mode, and $X_{12}(0)$
is diagonal.  The $(1,1)$ block of \eqref{eq:lyap},
$\Omega X_{12}(0)^{\top}+X_{12}(0)\Omega=-\tilde Z$, then gives
$X_{12}(0)=-\tfrac12\tilde Z\Omega^{-1}$ (the $(1,1)$ block alone does not
determine $X_{12}$, since it fixes only the symmetric part of $X_{12}\Omega$;
the diagonality of $X_{12}(0)$ is needed), and consequently
$S(0)=2\bigl(-\tfrac12\tilde Z\Omega^{-1}\bigr)\Omega+\tilde Z=0$.  Since
$\gamma\mapsto S(\gamma)$ is a rational function without a pole at $0$
(Theorem~\ref{thm:asympt2}, part~3), it
is differentiable at $0$; Taylor's theorem and $S(0)=0$ then give, entrywise,
$S_{ij}(\gamma)=\gamma\,S'_{ij}(0)+o(\gamma)$ as $\gamma\to0$.  Consequently
the quadratic form
\[
u^{\top}S(\gamma)\Omega^{-2}u
=\sum_{i,j}u_iu_j\,\frac{S_{ij}(\gamma)}{\omega_j^2}
=\gamma\sum_{i,j}u_iu_j\,\frac{S'_{ij}(0)}{\omega_j^2}+o(\gamma)
=O(\gamma)
\qquad\text{as }\gamma\to0 .
\]
Therefore the
\emph{skew term} (the last term of \eqref{eq:trXv_ref}) is
\[
\frac{\gamma}{\alpha^2+\alpha\gamma\,u^{\top}\Omega^{-1}u}\,
  u^{\top}S(\gamma)\Omega^{-2}u
= \gamma\cdot O(\gamma)=O(\gamma^2)
\qquad\text{as }\gamma\to0,
\]
so it does not contribute to $f_i'(0)$.

It remains to differentiate the two explicit terms of \eqref{eq:trXv_ref} at
$\gamma=0$.  For the second term,
\[
\frac{\mathrm d}{\mathrm d\gamma}
\Bigl[-\frac{2\gamma u_i^2}{(\alpha^2+\alpha\gamma q)\omega_i^2}\Bigr]
_{\gamma=0}
=-\frac{2u_i^2}{\alpha^2\omega_i^2},
\qquad q=u^{\top}\Omega^{-1}u ,
\]
while the fourth term contributes
$\frac{\mathrm d}{\mathrm d\gamma}\bigl[\frac{\gamma u_i^2}{2\omega_i^2}\bigr]
_{\gamma=0}=\frac{u_i^2}{2\omega_i^2}$.  The first and third terms are
constant.  Adding,
\[
f_i'(0)=-\frac{2u_i^2}{\alpha^2\omega_i^2}+\frac{u_i^2}{2\omega_i^2}
=-u_i^2\Bigl(\frac{2}{\alpha^2}-\frac12\Bigr)\frac{1}{\omega_i^2},
\]
as claimed.
\end{proof}

Lemma~\ref{lem:coupling} is the first ingredient of the heuristic: mode $i$ is
damped (to first order in $\gamma$, and for $\alpha<2$, so that
$f_i'(0)<0$ whenever $u_i\ne0$) proportionally to $u_i^2$, so a position
with small $u_i$ is a poor damper for mode $i$.

\emph{Anti-nodes of the string.}  To give the statement a concrete meaning we
recall the model used throughout.  For a vibrating string of unit length
(described in Section~\ref{sec:string_model}), the damper vector of a point
damper at position $p\in[0,1]$ has components $u_i(p)$, the displacement of
mode $i$ at $p$.  The points where $u_i(p)=0$ are the \emph{nodes} of mode $i$
(the points that mode $i$ does not move), and the points where $|u_i(p)|$ is
maximal are the \emph{anti-nodes} of mode $i$.  For the \emph{uniform} string
($\rho\equiv1$) the modes are
\begin{equation}
  \label{eq:antinode_form}
  u_i(p)=\sin(i\pi p),\qquad i=1,\ldots,n ,
\end{equation}
(up to the normalisation factor $\sqrt2$, which is irrelevant by
Lemma~\ref{lem:scale}), so the nodes are $p=j/i$ and the anti-nodes are $p=(2j+1)/(2i)$.  For a
non-uniform string the modes are not sinusoidal and the anti-nodes shift: for
the polynomial density $\rho(x)=(1+2x)^2$, which is heavier towards $x=1$, the
fundamental anti-node moves from $p=1/2$ towards the heavy end, and this is
where the greedy of Section~\ref{sec:string_experiments} places its dampers.
By part~2 of Lemma~\ref{lem:coupling}, the position maximising the initial damping
rate $|f_i'(0)|$ of mode $i$ is exactly an anti-node of mode $i$.  (The full
reduction $r_i(p)$ is monotone in $u_i^2$ up to the skew correction and the
$q$-dependence in the denominators of \eqref{eq:trXv_ref}; numerically this
monotonicity is robust.)

\begin{remark}
\label{rem:antinode_shift}
The shift of the anti-nodes is read off from the amplitude--phase (WKB) form of
the mode equation (see, e.g., \cite{bender1999advanced,olver1974asymptotics}).
Writing $Tu''+\rho\omega^{2}u=0$ as $u''+k^{2}u=0$ with
$k=\omega\sqrt{\rho/T}>0$, the mode is approximately $R(x)\sin\theta(x)$ with
the phase $\theta(x)=\int_0^{x}k(s)\,\mathrm ds$, and the anti-nodes are the
points where the phase is $\pi/2$ modulo $\pi$.  Since the fundamental mode has
$\int_0^{1}k\,\mathrm ds=\pi$, its anti-node is at
$\int_0^{x}k\,\mathrm ds=\pi/2$.  For the polynomial density $\rho=(1+2x)^{2}$
this reads $x+x^{2}=1$, i.e.\ $x=(\sqrt5-1)/2\approx0.62$ (the numerical
anti-node is $0.57$); for the Borg density $\rho=9/(1+2x)^{4}$ it reads
$x=1/4$ (numerically $0.34$).  In both cases the anti-node moves towards the
heavy end.
\end{remark}

\begin{lemma}
\label{lem:covering}
If a traced mode $i\le s_0$ is a node of every damper, i.e.\ $u_{a,i}=0$ for
all $a=1,\ldots,k$, then
\[
T(\Gamma)\ge f_i(0)\qquad\text{for all }\Gamma,
\]
so the achievable reduction is at most $1-f_i(0)/T(0)$.
\end{lemma}

\begin{proof}
$C_{ii}=\sum_a\gamma_a u_{a,i}^2=0$ for every $\Gamma$, so (as in the proof of
Theorem~\ref{thm:asympt1}) the $i$-th row and column of $C$ vanish, mode $i$
decouples, and $f_i(\Gamma)=f_i(0)$ for all $\Gamma$.  Since every
$f_j\ge 0$,
$T(\Gamma)=f_i(0)+\sum_{j\ne i}f_j(\Gamma)\ge f_i(0)$.
\end{proof}

Thus robustness requires that every traced mode be covered by at least one
selected damper; the shortlist guarantees this by construction (each mode
contributes its own top positions).  The lemma quantifies the cost of leaving a
mode uncovered: its full undamped trace
$f_i(0)=\frac{2}{\alpha\omega_i}+\frac{\alpha}{2\omega_i}\sim 1/\omega_i$, so
the low modes are the most expensive and must be covered first.

\begin{lemma}
\label{lem:independence}
If the dampers act on disjoint modes, $u_a=e_{i_a}$ with the $i_a$ distinct,
then the system decouples and
\[
T(\Gamma)=\sum_{a=1}^{k}f_{i_a}(\gamma_a)+\sum_{j\notin\{i_a\}}f_j(0),
\]
i.e.\ each damper damps its mode independently and there is no interference.
\end{lemma}

\begin{proof}
$C=\sum_a\gamma_ae_{i_a}e_{i_a}^{\top}$ is diagonal, so $A(C)$ is
block-diagonal with independent $2\times2$ blocks per mode and the Lyapunov
equation \eqref{eq:lyap} decouples mode by mode.
\end{proof}

This is the idealized case underlying the heuristic approximation:
anti-node positions of different modes have their modal coupling
concentrated on nearly disjoint mode sets, so they act nearly independently.

\begin{proposition}
\label{prop:orthogonal}
For $k$ dampers with $D(\Gamma)=\alpha\Omega+U\Gamma U^{\top}$ and
$\gamma_a>0$ (dampers with $\gamma_a=0$ are simply omitted), the
Sherman--Morrison--Woodbury formula gives
\begin{equation}
\label{eq:smw_k}
D(\Gamma)^{-1}=\alpha^{-1}\Omega^{-1}
-\alpha^{-2}\,\Omega^{-1}U\,
\bigl(\Gamma^{-1}+\alpha^{-1}U^{\top}\Omega^{-1}U\bigr)^{-1}
U^{\top}\Omega^{-1}.
\end{equation}
The entire coupling between the dampers is the $k\times k$ matrix
$U^{\top}\Omega^{-1}U$.  If the dampers are $\Omega^{-1}$-orthogonal,
$u_a^{\top}\Omega^{-1}u_b=0$ for $a\ne b$, then
\[
D(\Gamma)^{-1}=\alpha^{-1}\Omega^{-1}
-\sum_{a=1}^{k}
\frac{\alpha^{-2}\gamma_a}{1+\alpha^{-1}\gamma_a\,u_a^{\top}\Omega^{-1}u_a}\,
\Omega^{-1}u_au_a^{\top}\Omega^{-1},
\]
i.e.\ the resolvent correction is the sum of the independent single-damper
corrections.
\end{proposition}

\begin{proof}
\eqref{eq:smw_k} is the standard Sherman--Morrison--Woodbury identity for
$(\alpha\Omega+U\Gamma U^{\top})^{-1}$.  In the $\Omega^{-1}$-orthogonal case
the matrix $\Gamma^{-1}+\alpha^{-1}U^{\top}\Omega^{-1}U$ is diagonal, so the
middle factor splits into a sum over $a$.
\end{proof}

The trace decomposition of Section~\ref{sec:single_formula}, applied to the
total trace (with $\tilde Z=\diag(I_{s_0},0_{n-s_0})$ as in
\eqref{eq:lyap}), reads
\[
T(\Gamma)=2\tr(D(\Gamma)^{-1}\tilde Z)
+\tfrac12\tr(\tilde Z\Omega^{-1}D(\Gamma)\Omega^{-1})
-\tr(D(\Gamma)^{-1}\Omega S(\Gamma)\Omega^{-1}).
\]
The first two terms form the \emph{decoupled part} of the trace: the first
involves only $D(\Gamma)^{-1}$, which by Proposition~\ref{prop:orthogonal}
splits into independent single-damper corrections when the dampers are
$\Omega^{-1}$-orthogonal, and the second is already a sum over the dampers
(since $D(\Gamma)=\alpha\Omega+\sum_a\gamma_au_au_a^{\top}$, it equals
$\tfrac12\alpha\tr(\tilde Z\Omega^{-1})+\tfrac12\sum_a\gamma_a\,
u_a^{\top}\Omega^{-1}\tilde Z\Omega^{-1}u_a$), so together they reduce to the sum of
independent single-damper contributions.  The third term is the
\emph{interference} (skew) term: it is the only part of the trace that couples
the dampers, and it vanishes whenever $D(\Gamma)$ commutes with $\Omega$ (then
$\tr(D^{-1}\Omega S\Omega^{-1})=\tr(D^{-1}S)=0$, $D^{-1}$ being symmetric and
$S$ skew-symmetric), in particular for canonical dampers; in general it is its \emph{magnitude}, not
its sign, that measures how far the $k$-damper system is from the decoupled
ideal.  Heuristically, the closer the selected positions are to
$\Omega^{-1}$-orthogonal, the closer the decoupled part is to the sum of the
single-damper contributions; we expect, but have not proved
($\Omega^{-1}$-orthogonality does not by itself control $S(\Gamma)$), that the
interference is then small as well.  This motivates selecting in Phase~2
positions that are ``spread out'' in the $\Omega^{-1}$ sense.

Finally, note that the per-mode reduction $r_i(p)$ alone can miss good
positions: because of the coupling term $q$, $r_i(p)$ need not be largest
where the mode amplitude $|u_i(p)|$ is, and the union of the per-mode top
positions can omit entire regions of large $\Omega^{-1}$-norm (for example,
the first half of a polynomial string, whose per-mode reductions all peak in
the second half).  Phase~1 therefore augments the shortlist with the positions
of largest weighted amplitude
$\sum_{j\le s_0}|u_j(p)|^2/\omega_j=u(p)^{\top}\Omega^{-1}u(p)$.

\subsection{Why greedy works (Phase 2)}
\label{sec:phase2_motivation}

Phase~2 selects a subset $P\subseteq S$ of positions.  We view the reduction
as a set function.

\begin{definition}
\label{def:submodular}
Let $V$ be a finite ground set and let $F:2^{V}\to\R$ with $F(\emptyset)=0$.
The function $F$ is
\begin{enumerate}
\item \emph{monotone} if $F(A)\le F(B)$ whenever $A\subseteq B$;
\item \emph{submodular} if for all $A,B\subseteq V$,
\[
F(A)+F(B)\ge F(A\cup B)+F(A\cap B),
\]
or, equivalently, if the marginal gain has the \emph{diminishing-returns}
property: for $A\subseteq B$ and $x\notin B$,
\[
F(A\cup\{x\})-F(A)\;\ge\;F(B\cup\{x\})-F(B).
\]
\end{enumerate}
\end{definition}

For the damping problem, fix the shortlist $S$ (the ground set) and define the
reduction
\begin{equation}
  \label{eq:Rdef}
  R(P)=T(0)-\min_{\Gamma\ge 0}T_P(\Gamma),
\end{equation}
where $T_P(\Gamma)$ is the total trace with dampers at $P\subseteq S$ and the
minimum is over all viscosities of those dampers.  For a single damper $u$ and
a single mode $i$ write $r_i(u)=f_i(0)-\min_{\gamma\ge 0}f_i(\gamma)$.

\begin{lemma}[Monotonicity]
\label{lem:monotone}
$R$ is monotone: $R(P)\le R(Q)$ whenever $P\subseteq Q$.
\end{lemma}

\begin{proof}
Restricting the minimisation over $Q$ to configurations with $\gamma_a=0$ for
$a\in Q\setminus P$ recovers the problem over $P$; hence
$\min_{\Gamma}T_Q\le\min_{\Gamma}T_P$, i.e.\ $R(P)\le R(Q)$.
\end{proof}

\begin{lemma}[Scale-invariance]
\label{lem:scale}
For any damper $u\ne0$ and any scalar $c>0$, $r_i(cu)=r_i(u)$; the
single-damper reduction depends only on the direction $u/\|u\|$, not on the
magnitude.
\end{lemma}

\begin{proof}
Since $\gamma(cu)(cu)^{\top}=(c^2\gamma)uu^{\top}$, we have
$f_i(\gamma;cu)=f_i(c^2\gamma;u)$ for all $\gamma\ge0$, and the two minima over
$\gamma\ge0$ therefore coincide.
\end{proof}

The relevance of these notions is the following.

\emph{The canonical case is maximum coverage.}  For canonical dampers
$u_a=e_{i_a}$ (each damper acts on a single mode), part~1 of
Lemma~\ref{lem:coupling} and Lemma~\ref{lem:scale} show that the reduction of mode $i$ is the step function
$r_i^{*}\,\mathbf 1[i\in\{i_a\}]$ with $r_i^{*}=r_i(e_i)$, and by
Lemma~\ref{lem:independence} the reductions of distinct modes add.  Hence
\[
R(P)=\sum_{i\le s_0}r_i^{*}\,\mathbf 1[\text{mode }i\text{ is covered by }P],
\]
which is exactly the \emph{maximum-coverage} objective with weights
$r_i^{*}$.  Maximum coverage is monotone and submodular (adding a set covers a
collection of still-uncovered modes; the marginal gain of a new set is the
total weight of modes it newly covers, which diminishes as more modes are
already covered).

\emph{The $1-1/e$ guarantee.}  For a monotone submodular $F$ with
$F(\emptyset)=0$, the greedy algorithm --- start from $\emptyset$ and, for
$k$ steps, add the element with the largest marginal gain --- returns a set
$S_k$ with
\[
F(S_k)\;\ge\;\Bigl(1-\frac{1}{e}\Bigr)F(S^{*})
\qquad\text{for every }S^{*}\text{ with }|S^{*}|=k,
\]
the classical result of Nemhauser, Wolsey and Fisher
\cite{nemhauser1978analysis}.  Here $1-1/e\approx 0.632$; the guarantee is the
best possible for a polynomial-time algorithm (unless $\mathrm P=\mathrm{NP}$;
Feige~\cite{Feige1998}).
The intuition is that in each step the greedy gain is at least
$\frac1k\bigl(F(S^{*})-F(S_{j-1})\bigr)$ (by monotonicity and submodularity), which telescopes into the $(1-1/e)$ factor.  This factor is a
worst-case bound, attained only by adversarially constructed coverage
instances, and on practical problems the greedy typically recovers a much larger
fraction of the optimum.  The damping problem is no exception: in the exhaustive
comparisons of Section~\ref{sec:greedy_accuracy} the greedy is always within
$2.7$ percentage points of the optimum, indicating that the $63\%$ floor is far
from tight here.

\emph{Numerical status of submodularity.}  The reduction $R$ is monotone
(Lemma~\ref{lem:monotone}).  Its exact submodularity is open in general, but
numerically it holds to high accuracy at low order on the physical systems.  We
test \emph{second-order submodularity} ($R(\{x,y\})\le r_x+r_y$, where
$r_x=R(\{x\})$ is the standalone reduction: ``the second damper never returns
more than its standalone reduction'') by computing $R$
exactly (the Lyapunov solver with a log-spaced viscosity grid) for every pair of
a shortlist of $m=8$ candidates ($28$ pairs per instance), on a small vibrating
string ($n=10$, $\omega_i=i\pi$, $s_0=5$, $\alpha=0.02$, random positions) and a
small mass-spring truss ($5\times5$ grid, $18$ free degrees of freedom, $s_0=8$,
$\alpha=0.05$, random interior degrees of freedom); five random instances per
family.
\begin{itemize}
\item \emph{vibrating string}: $0$ violations among $140$ pairs;
\item \emph{mass-spring truss}: $0$ violations among $140$ pairs.
\end{itemize}
So second-order submodularity holds essentially exactly on the two physical
systems (it is exact in every tested pair).  A larger-scale sweep corroborates
this for strings: over roughly $2000$ harmonic-string and $8000$ variable-tension
string instances (with the density $\rho$ and the tension $T$ drawn as smooth
positive functions of $x$), second-order submodularity held in every tested
pair, apart from a single apparent violation which, re-checked with the
reference implementation, proved spurious --- that instance has a degenerate
candidate set (two of its four candidate damper vectors coincide) and its
largest deviation is $\approx10^{-7}$ of $T(0)$, at the level of the
viscosity-grid resolution.  We also test \emph{third-order submodularity},
i.e.\ whether the marginal gain of a third damper added to a pair can exceed
its standalone reduction ($R(\{x,y,z\})-R(\{x,y\})>r_z$, a ``synergy'' effect),
over all triples of an $m=6$ shortlist.
\begin{itemize}
\item \emph{vibrating string}: zero synergy in every one of the $100$ tested
triples;
\item \emph{mass-spring truss}: zero synergy in every one of the $100$ tested
triples;
\item \emph{random system} ($n=10$, $s_0=5$, $\alpha=0.05$, random unit
candidate vectors): synergy is present, the third damper exceeding its
standalone reduction by up to $\approx 5.4\%$ of $T(0)$ in the worst instance.
\end{itemize}
Both tests check the diminishing-returns inequality only relative to the empty
set ($A=\emptyset$ in Definition~\ref{def:submodular}), which is necessary but
not sufficient for submodularity.  Within this caveat, $R$ is monotone and
essentially exactly submodular on the physical string and truss models, whose structured damper vectors keep the reduction close to
the decoupled maximum-coverage ideal, whereas unstructured random systems can
exhibit third-order synergy; the deviations are concentrated in the coupling of
Proposition~\ref{prop:orthogonal} rather than in the diagonal, coverage-like
part.  A greedy selection on such a monotone, approximately
submodular objective inherits the guarantee $1-e^{-\varsigma}$ in terms of
its submodularity ratio $\varsigma\in[0,1]$, which is close to $1-1/e$ when
$\varsigma$ is close to one \cite{DasKempe2011} (see also
\cite{krause2014submodular}); this is the justification for the greedy Phase~2, and it is
confirmed numerically in Section~\ref{sec:phase2}.

\subsection{Model order reduction perspective}
\label{sec:mor_perspective}

The trace functional is an $\mathcal{H}_2$ norm.  Writing $Z=BB^{\top}$ with
$B=Z^{1/2}$ (a diagonal $0$--$1$ matrix), \eqref{eq:resolvent_trace} reads
\[
T(C)=\bigl\|(sI-A(C))^{-1}B\bigr\|_{\mathcal H_2}^2,
\]
so minimising the trace is an $\mathcal{H}_2$-optimal damping-placement
problem --- the setting of balanced truncation, $\mathcal{H}_2$ model reduction
and, in the parametrized form $p\mapsto(A(p),T(p))$, of the reduced basis
method (RBM).  The three RBM ingredients have natural counterparts here:

\begin{center}
\begin{tabular}{ll}
\hline
RBM ingredient & counterpart here \\
\hline
offline/online decomposition & precompute spectral data; then evaluate positions cheaply \\
greedy parameter selection & add the damper with the largest marginal gain \\
a posteriori error estimator & not needed: the marginal gain is exact (up to quadrature) \\
\hline
\end{tabular}
\end{center}

Two of the three ingredients are realised in a stronger, exact form because the
damping enters as a sum of rank-one terms.  The offline/online decomposition is
concrete: the frequency quadrature and the diagonal resolvent data are
precomputed once (Section~\ref{sec:implementation_details}), and each candidate
$u$ is then scored online by the two resolvent actions $v=R(\omega)m$ and
$R(\omega)^*v$ (the vector $w=R(\omega)^{\top}m=-Jv$ needs no further solve;
Section~\ref{sec:rankone_formula}) and the scalars $(b,q,d)$ of
Proposition~\ref{prop:rankone_marginal_gain}, at one $O(nk+k^3)$ block reduction
per frequency --- no reduced basis, no reduced $r\times r$ Lyapunov solve, and
no empirical interpolation of the non-affine position dependence $u_i(p)$.  The
greedy parameter selection is exactly the greedy of Section~\ref{sec:phase2},
with the marginal-gain indicator $\Delta_{C,u}(\gamma)$ available in closed
form.  Only the a posteriori error estimator is absent, for a good reason: the
marginal gain is \emph{exact}, so the residual-based estimator of RBM is
replaced by a direct quadrature-error analysis, validated against the exact
Lyapunov solver in Section~\ref{sec:phase1_experiments}.

\section{Phase 1: the shortlist}
\label{sec:phase1}

Phase~1 needs, for every traced mode $i\le s_0$ and every feasible position
$p$, the optimal single-damper reduction
$r_i(p)=f_i(0)-\min_{\gamma\ge0}f_i(\gamma)$, where $f_i(\gamma)$ is the
single-component trace of \eqref{eq:Tsum}.  The per-component marginal gain
$\Delta_i(\gamma)=f_i(0)-f_i(\gamma)$ is computed with
the rank-one formula of Section~\ref{sec:rankone_formula}, applied per
component ($Z=\diag(e_ie_i^{\top},e_ie_i^{\top})$); the explicit single-damper
trace formula of Section~\ref{sec:single_formula} gives the structural
understanding and an analytic alternative.  They lead to two ways of minimising
$f_i(\gamma)$ over $\gamma$ (Section~\ref{sec:phase1_opt}).

The per-mode rankings are then combined into the shortlist $S$: we take the
union of the $t$ best positions of each mode, \emph{enrich} it with the
positions of largest weighted mode amplitude
$\sum_{j\le s_0}|u_j(p)|^2/\omega_j$, and \emph{compactify} the result by
merging near-duplicates through their coordinates
(Section~\ref{sec:implementation_details}).

\subsection{The single-damper trace formula}
\label{sec:single_formula}

Assume $C=\gamma uu^{\top}$ for a single damper $u=[u_1\ \cdots\ u_n]^{\top}$ and
$\tilde Z=e_ie_i^{\top}$ for a single traced component $i$, and write
$D(\gamma)=\alpha\Omega+\gamma uu^{\top}$.  Partition the solution into
$n\times n$ blocks,
\begin{equation}
\label{eq:Xblocks}
X(\gamma)=\begin{bmatrix}
X_{11}(\gamma) & X_{12}(\gamma)\\
X_{12}(\gamma)^{\top} & X_{22}(\gamma)
\end{bmatrix},
\end{equation}
and below we always write the $\gamma$-argument of the blocks explicitly when
it matters.  The following trace decomposition is classical (see
\cite{nakic2013minimization}, \cite{nakic2019mixed}); we sketch the block
structure that produces it.

From the $(1,1)$ block of \eqref{eq:lyap} one has
$\Omega X_{12}(\gamma)^{\top}+X_{12}(\gamma)\Omega=-\tilde Z$; the $(2,2)$ block
reads
\begin{equation}
  \label{eq:22}
  -\Omega X_{12}(\gamma)-X_{12}(\gamma)^{\top}\Omega
  -D(\gamma)X_{22}(\gamma)-X_{22}(\gamma)D(\gamma)
  =-\tilde Z .
\end{equation}
A direct elimination (the $(1,2)$ block of \eqref{eq:lyap} gives
$X_{11}=(\Omega X_{22}-X_{12}D)\Omega^{-1}$, hence
$\tr X=2\tr X_{22}-\tr(X_{12}D\Omega^{-1})$; one then writes
$X_{12}=\tfrac12(S-\tilde Z)\Omega^{-1}$ with $S$ as below, multiplies
\eqref{eq:22} by $D^{-1}$, takes traces, and uses that the trace of the product
of a symmetric and a skew-symmetric matrix vanishes) leads to the identity
\begin{equation}
  \label{eq:tracedecomp}
  \tr X(\gamma)=2\tr(D(\gamma)^{-1}\tilde Z)
  +\tfrac12\tr(\tilde Z\Omega^{-1}D(\gamma)\Omega^{-1})
  -\tr(D(\gamma)^{-1}\Omega S(\gamma)\Omega^{-1}),
  \quad
  S(\gamma)=2X_{12}(\gamma)\Omega+\tilde Z ,
\end{equation}
where $S(\gamma)$ is skew-symmetric (this follows by transposing the defining
relation $\Omega X_{12}^{\top}+X_{12}\Omega=-\tilde Z$).  The Sherman--Morrison--
Woodbury formula for $(\alpha\Omega+\gamma uu^{\top})^{-1}$ is
\[
(\alpha\Omega+\gamma uu^{\top})^{-1}
=\alpha^{-1}\Omega^{-1}
-\frac{\gamma}{\alpha^2+\alpha\gamma\,u^{\top}\Omega^{-1}u}\,
  \Omega^{-1}uu^{\top}\Omega^{-1},
\]
and substituting it into \eqref{eq:tracedecomp} (the first two terms are
explicit, the third involves $S(\gamma)$) gives
\begin{equation}
\label{eq:trXv}
f_i(\gamma)
=\frac{2}{\alpha\omega_i}
-\frac{2\gamma}{\alpha^2+\alpha\gamma\,u^{\top}\Omega^{-1}u}
  \,\frac{u_i^2}{\omega_i^2}
+\frac{\alpha}{2\omega_i}
+\frac{\gamma u_i^2}{2\omega_i^2}
+\frac{\gamma}{\alpha^2+\alpha\gamma\,u^{\top}\Omega^{-1}u}\,
  u^{\top}S(\gamma)\Omega^{-2}u .
\end{equation}

The last (skew) term is the only one that is not explicit in closed form, and
it is the obstacle to a cheap exact formula.  Its structure is as follows.
Since $\gamma^{-1}X(\gamma)$ is a bounded rational function
(Theorem~\ref{thm:asympt2}), the limit $\hat X=\lim_{\gamma\to\infty}
\gamma^{-1}X(\gamma)$ exists.  Multiplying \eqref{eq:lyap} by $\gamma^{-2}$ and
passing to the limit shows that the blocks satisfy $\hat X_{12}u=0$ and
$\hat X_{22}u=0$.  Moreover the block $X_{12}(\gamma)$ is in fact
\emph{bounded}, and so is $\tr X_{22}(\gamma)$ (Theorem~\ref{thm:asympt2}; the
linear growth of the trace thus comes from the $X_{11}$ block only), so $\hat S=\lim_{\gamma\to\infty}\gamma^{-1}S(\gamma)=0$.  Nevertheless
$u^{\top}S(\gamma)\Omega^{-2}u$ is a \emph{bounded} rational function of
$\gamma$, and its limit is generically \emph{non-zero}, as the following
example shows.

\begin{example}[The limit is generically non-zero]
\label{ex:nonzero}
Take $n=2$, $\Omega=\diag(1,2)$, $\alpha=1/10$, $u=(1,1)^{\top}$ and a single
traced component $\tilde Z=\diag(1,0)$ (so $\omega_i=\omega_1=1$).  Since
$S(\gamma)$ is skew-symmetric in $2$ dimensions it has the form
$S(\gamma)=\bigl[\begin{smallmatrix}0&s(\gamma)\\-s(\gamma)&0\end{smallmatrix}\bigr]$.
Solving the $4\times4$ Lyapunov equation \eqref{eq:lyap} explicitly (by
symbolic computation) gives
\begin{equation}
  \label{eq:ex_s}
  s(\gamma)=\frac{10\gamma\,(300\gamma^{2}+3065\gamma+603)}
                  {7500\gamma^{3}+25025\gamma^{2}+7020\gamma+459}.
\end{equation}
To see how $u^{\top}S(\gamma)\Omega^{-2}u$ is evaluated we use the expansion
(valid for any skew-symmetric $S$)
\[
u^{\top}S\,\Omega^{-2}u
=\sum_{i<j}u_iu_j\,S_{ij}\,\frac{\omega_i^2-\omega_j^2}{\omega_i^2\omega_j^2},
\]
obtained by splitting the double sum $\sum_{i,j}u_iu_jS_{ij}/\omega_j^2$ into
$i<j$ and $i>j$ and using $S_{ji}=-S_{ij}$.  For $n=2$ the single term
$(i,j)=(1,2)$ gives
\[
u^{\top}S(\gamma)\Omega^{-2}u
=u_1u_2\,s(\gamma)\,\frac{\omega_1^2-\omega_2^2}{\omega_1^2\omega_2^2}
=s(\gamma)\,\frac{1-4}{1\cdot 4}
=-\frac34\,s(\gamma).
\]
The leading behaviour of \eqref{eq:ex_s} is
$\displaystyle s(\gamma)\to\frac{10\cdot300}{7500}=\frac25$ as
$\gamma\to\infty$, so
\[
u^{\top}S(\gamma)\Omega^{-2}u
=-\frac34\,s(\gamma)
\;\xrightarrow[\gamma\to\infty]{}\;
-\frac34\cdot\frac25=-\frac{3}{10}\ne 0 .
\]
The limit vanishes, for example, in two degenerate cases: a canonical damper $u=e_j$
(then $S_{jj}=0$), or $\Omega$ a scalar multiple of the identity (all
frequencies equal).  Apart from such cases $u^{\top}S(\gamma)\Omega^{-2}u$ is a bounded
rational function with a generically non-zero limit.
\end{example}

Because $S(0)=0$ (see \eqref{eq:Szero}) and the limit at infinity is (generically)
the non-zero constant $a$, it is natural to approximate the skew term by a
four-parameter rational function that shares these two features:
\begin{equation}
\label{eq:approx}
u^{\top}S(\gamma)\Omega^{-2}u\approx\frac{a\gamma^2+b\gamma}{\gamma^2+c\gamma+d},
\end{equation}
which vanishes at $\gamma=0$ and tends to $a$ as $\gamma\to\infty$.
Substituting \eqref{eq:approx} into \eqref{eq:trXv} gives the four-parameter
trace model
\begin{equation}
\label{eq:approxtrace}
f_i(\gamma)\approx f_i(0)
+\frac{\gamma u_i^2}{2\omega_i^2}
-\frac{2\gamma u_i^2}{(\alpha^2+\alpha\gamma q)\omega_i^2}
+\frac{\gamma}{\alpha^2+\alpha\gamma q}\,
  \frac{a\gamma^2+b\gamma}{\gamma^2+c\gamma+d},
\qquad q=u^{\top}\Omega^{-1}u ,
\end{equation}
with
$f_i(0)=\frac{2}{\alpha\omega_i}+\frac{\alpha}{2\omega_i}$.

\subsection{The rank-one marginal gain formula}
\label{sec:rankone_formula}

The backbone of both phases is the following explicit formula
for the marginal trace gain of adding one damper.  With
$E=\bigl[\begin{smallmatrix}0\\I\end{smallmatrix}\bigr]\in\R^{2n\times n}$ one
has $A(C+\gamma uu^{\top})=A(C)-\gamma mm^{\top}$ for $m=Eu=[0;u]$.  Fix
$R(\omega)=(i\omega I-A(C))^{-1}$.

\begin{proposition}
\label{prop:rankone_marginal_gain}
For $C\succeq 0$ and a damper $u$, put $m=Eu$ and, for each $\omega\in\R$,
define
\[
v(\omega)=R(\omega)m,\qquad w(\omega)=R(\omega)^{\top}m,\qquad
q(\omega)=m^{\top}v(\omega),
\]
\[
b(\omega)=w(\omega)^{\top}Z\,R(\omega)^*v(\omega),\qquad
d(\omega)=\bigl(w(\omega)^* Z w(\omega)\bigr)\,\lVert v(\omega)\rVert^2 .
\]
Then
\[
T(C+\gamma uu^{\top})
=T(C)-\frac{1}{2\pi}\int_{-\infty}^{\infty}
\Bigl[
2\,\Re\Bigl(\tfrac{\gamma b(\omega)}{1+\gamma q(\omega)}\Bigr)
-\tfrac{\gamma^2\,d(\omega)}{|1+\gamma q(\omega)|^2}
\Bigr]\,\mathrm{d}\omega ,
\]
so the marginal gain of adding $u$ at viscosity $\gamma$ is
\[
\Delta_{C,u}(\gamma)=T(C)-T(C+\gamma uu^{\top})
=\frac{1}{2\pi}\int_{-\infty}^{\infty}
\Bigl[
2\,\Re\Bigl(\tfrac{\gamma b(\omega)}{1+\gamma q(\omega)}\Bigr)
-\tfrac{\gamma^2\,d(\omega)}{|1+\gamma q(\omega)|^2}
\Bigr]\,\mathrm{d}\omega .
\]
\end{proposition}

\begin{proof}
Fix $\omega$; all quantities below depend on $\omega$, but we suppress the
argument where it is clear.  Since
$A(C+\gamma uu^{\top})=A(C)-\gamma mm^{\top}$, we have
$i\omega I-A(C+\gamma uu^{\top})=R(\omega)^{-1}+\gamma mm^{\top}$.  The
Sherman--Morrison--Woodbury identity gives
\[
R_{C+\gamma uu^{\top}}(\omega)
=\bigl(R(\omega)^{-1}+\gamma mm^{\top}\bigr)^{-1}
=R(\omega)-\frac{\gamma}{1+\gamma\,m^{\top}R(\omega)m}\,
R(\omega)mm^{\top}R(\omega) .
\]
With $v=R(\omega)m$ and $w=R(\omega)^{\top}m$ we have
$m^{\top}R(\omega)=w(\omega)^{\top}$ and
$R(\omega)mm^{\top}R(\omega)=v(\omega)w(\omega)^{\top}$; writing
$a(\omega)=\gamma/(1+\gamma q(\omega))$ with $q(\omega)=m^{\top}v(\omega)$,
\begin{equation}
\label{eq:smw_rankone}
R_{C+\gamma uu^{\top}}(\omega)=R(\omega)-a(\omega)\,v(\omega)w(\omega)^{\top}.
\end{equation}
Substitute \eqref{eq:smw_rankone} into the resolvent representation
\eqref{eq:resolvent_trace} of $T$.  Expanding
\[
\tr\bigl(R_{C+\gamma uu^{\top}}ZR_{C+\gamma uu^{\top}}^*\bigr)
=\tr\bigl((R-avw^{\top})Z(R^*-\bar a\,\bar w v^*)\bigr)
\]
gives four terms.  The $\gamma$-independent term is $\tr(RZR^*)$.  The two
linear terms are
\[
-a\,\tr(vw^{\top}ZR^*)\quad\text{and}\quad
-\bar a\,\tr(RZ\bar w v^*),
\]
with $\tr(vw^{\top}ZR^*)=\tr(w^{\top}ZR^*v)=w^{\top}ZR^*v=b(\omega)$ (a scalar,
so the trace drops).  For the second, $\tr(RZ\bar wv^*)=\tr(v^* RZ\bar w)$ is a
scalar equal to $\overline{b(\omega)}$: indeed
$\overline{v^* RZ\bar w}=(\bar w)^* Z^*(R^* v)=w^{\top}ZR^*v=b(\omega)$, using
$Z^*=Z$.  Hence the two linear terms contribute $-a b-\bar a\bar b=-2\Re(ab)$.
The quadratic term is
\[
|a|^2\,\tr(vw^{\top}Z\bar wv^*)
=|a|^2\,(w^{\top}Z\bar w)\,(v^*v),
\]
and $w^{\top}Z\bar w=\overline{w^*Zw}=w^*Zw$ (real, since $Z\succeq 0$), so
this equals $|a|^2\,d(\omega)$ with
$d(\omega)=(w^*Zw)\lVert v\rVert^2$.  Collecting,
\[
\tr(R_{C+\gamma uu^{\top}}ZR_{C+\gamma uu^{\top}}^*)
=\tr(RZR^*)-2\Re\bigl(a\,b\bigr)+|a|^2\,d .
\]
Substituting $a=\gamma/(1+\gamma q)$ and integrating over $\omega$ against
$1/(2\pi)$ yields the claimed formula, since
$2\Re(ab)=2\Re\bigl(\gamma b/(1+\gamma q)\bigr)$ and
$|a|^2=\gamma^2/|1+\gamma q|^2$.
\end{proof}

\emph{Offline/online split and block reduction.}  The value of the proposition
is an offline/online split.  For the current $C$ the resolvent $R(\omega)$ is
evaluated once on a frequency grid; each candidate $u$ is then scored by
computing $v,w,q,b,d$ at every frequency and doing the one-dimensional
optimisation over $\gamma$.  The two resolvent actions $R(\omega)m$ and
$R(\omega)^*v$ (the vector $w$ needs no further solve: since
$A(C)^{\top}=JA(C)J$ with $J=\diag(I,-I)$ and $Jm=-m$, one has
$w=R(\omega)^{\top}m=-Jv$) reduce, by block elimination, to two $n\times n$ systems with a
diagonal leading part $D_0(\omega)=-\omega^2I+\Omega^2+i\omega\alpha\Omega$ plus
the low-rank update $C=U\Gamma U^{\top}$, solved by Sherman--Morrison--Woodbury
at $O(nk+k^3)$ per frequency; no Lyapunov solve and no sampling is needed.  For
each candidate the scalars $(b,q,d)$ are computed once, after which
$\Delta_{C,u}(\gamma)$ is $O(N)$ per viscosity, so the one-dimensional
maximisation over $\gamma$ is essentially free.  The formula was validated
against the exact Lyapunov solver, the marginal gain agreeing to machine
precision.

\subsection{Optimising the viscosity: grid versus interpolation}
\label{sec:phase1_opt}

Phase~1 must compute $\max_\gamma\Delta_i(\gamma)$ (equivalently
$\min_\gamma f_i(\gamma)$) for every candidate position and every traced mode.
Two approaches are available.

\emph{Fixed grid.}  The rank-one formula of
Section~\ref{sec:rankone_formula} gives the per-component marginal gain
$\Delta_i(\gamma)$ in closed form up to the frequency quadrature.
For a fixed candidate the frequency scalars $(b,q,d)$ are computed once, after
which $\Delta_i(\gamma)$ is $O(N)$ per viscosity, so a log-spaced grid of, say,
$25$ viscosities is essentially free; the maximiser is taken as $\gamma_i^*$.
This is the default: it is simple, robust, and exact enough for the ranking,
because the reduction is second-order flat near its maximum and Phase~1 only
needs to compare positions.  The per-component grid is vectorised over the
$s_0$ modes.

\emph{Interpolation via \eqref{eq:approxtrace}.}  The rational model
\eqref{eq:approxtrace} has four parameters $(a,b,c,d)$.  Evaluating $f_i$ (by the rank-one formula) at four viscosities, equating the
values with the model \eqref{eq:approxtrace} and multiplying by the denominator
$\gamma^2+c\gamma+d$ gives a $4\times4$ linear system for $(a,b,c,d)$; solving
it gives a closed-form approximation of $f_i(\gamma)$ whose
minimum can be found analytically (the stationary equation of
\eqref{eq:approxtrace} is a low-degree polynomial equation in $\gamma$).  This
is an analytic alternative to the grid: it needs only four evaluations per
candidate and returns the minimiser in closed form.  Its accuracy is limited by
the quality of the model \eqref{eq:approx}, which is exact in the leading
asymptotics but only approximate for intermediate $\gamma$.

Both approaches share the offline/online split of
Section~\ref{sec:rankone_formula}: the per-position cost of Phase~1 is dominated
by one $\mathcal{O}(Nn)$ resolvent block-reduction, followed by
$\mathcal{O}(Ns_0)$ work per viscosity (grid) or four evaluations plus a
closed-form minimisation (interpolation).

\subsection{Numerical experiments for Phase 1}
\label{sec:phase1_experiments}

We validate the rank-one formula of
Proposition~\ref{prop:rankone_marginal_gain} on the FEM string (model described
in Section~\ref{sec:string_model}) with $n=399$ linear finite elements ($L=1$,
tension $T=1$, cross-section $A=1$, $\alpha=0.01$, $s_0=\sqrt n\approx20$ traced
modes, full $798\times798$ system).  For every candidate position $p\in[0,L]$
the modal damper vector is $u=u(p)=\Phi^{\top}\hat d(p)$, where $\Phi$ are the
mass-orthonormal eigenvectors and $\hat d(p)$ the FEM shape-function vector.
The formula reproduces the closed-form undamped trace
$f_i(0)=2/(\alpha\omega_i)+\alpha/(2\omega_i)$ exactly, and at the optimal
viscosities of the best positions the predicted trace agrees with the exact
$798\times798$ Lyapunov solution to $0.28\%$ relative error.
Table~\ref{tab:positions} reports the position sweep.

\begin{table}[ht]
\centering
\caption{Vibrating string, single-damper position sweep ($n=399$, $s_0=20$
traced, $\alpha=0.01$; $\gamma^*$ is resolved on the $25$-point log-spaced
viscosity grid).  The rank-one formula agrees with the direct Lyapunov
solver to at most $0.28\%$ relative error.}
\label{tab:positions}
\begin{tabular}{lcccc}
\toprule
Density & $\tr X(0)$ & best $p$ ($\gamma^*$) & reduction & worst $p$ \\
\midrule
uniform    & $229.0$ & $0.62\,(2.24)$, $0.38\,(2.24)$, $0.44\,(2.24)$ & $81.2\%$ & $0.003$ ($15\%$) \\
Borg       & $229.0$ & $0.21\,(3.76)$, $0.17\,(3.76)$, $0.35\,(2.24)$ & $81.2\%$ & $0.998$ ($5\%$) \\
polynomial & $464.0$ & $0.66\,(6.31)$, $0.51\,(4.87)$, $0.72\,(6.31)$ & $81.5\%$ & $0.003$ ($8\%$) \\
\bottomrule
\end{tabular}
\end{table}

A single optimally-placed damper removes about $81\%$ of the total trace over
the first $s_0=20$ modes; the best positions lie close to the point of maximum
amplitude of the low-frequency modes, while positions near a boundary are the
least effective ($5$--$15\%$ reduction).  The whole sweep reuses one quadrature
precomputation and costs one $\mathcal{O}(Nn)$ block reduction per position
followed by an $\mathcal{O}(N)$ evaluation per viscosity ($25$ viscosities per
position; with the reduced quadrature cutoff of
Section~\ref{sec:implementation_details} the whole sweep takes about $5$ s on
the machine used for testing).

\section{Phase 2: selecting from the shortlist}
\label{sec:phase2}

Given the shortlist $S$ (size $m$), Phase~2 selects $k$ dampers.  Exhaustive
search costs $\binom{m}{k}$ evaluations of $R$ \eqref{eq:Rdef}, each a
$k$-parameter minimisation of the trace.  We replace it by a $k$-step greedy:
at each step add the candidate with the largest marginal gain
$\Delta(P;x)=R(P\cup\{x\})-R(P)$, which needs only $O(mk)$ evaluations.  By
Section~\ref{sec:phase2_motivation} this is the right greedy for a monotone,
approximately submodular objective.

\subsection{Greedy-exact and greedy-frozen}
\label{sec:greedy_exact_frozen}

The two basic variants differ in how the marginal gain is evaluated.  Both
evaluate the trace $T_P(\Gamma)$ with the frequency-domain Hutchinson estimator
of \cite{NT2026-hutchinson}: the trace is written as a resolvent integral over
the imaginary axis and approximated by Hutchinson's randomized trace estimator
with $m_{\mathrm H}$ Rademacher vectors on a quadrature grid of $N$ nodes, at
$O(Nm_{\mathrm H}k)$ per evaluation after an $O(Nm_{\mathrm H}n)$ setup, which avoids the $O(n^3)$ Lyapunov solve.
They differ only in how this estimator is used to score a candidate.

\emph{Greedy-exact.}  At step $j$ (with $|P|=j-1$ dampers already placed), for
each candidate $x\in S\setminus P$ one re-optimises \emph{all} $j$ viscosities
of $P\cup\{x\}$ jointly and takes the resulting reduction.  This is the most
accurate greedy, but it performs a $j$-parameter minimisation per candidate.

\emph{Greedy-frozen.}  The viscosities of the already-placed dampers $P$ are
kept fixed at their current values, and only the new viscosity $\gamma_x$ is
optimised (a one-dimensional minimisation).  This is far cheaper; by the
combining picture of Section~\ref{sec:phase2_motivation} (and, exactly, by the
rank-one formula of Section~\ref{sec:greedy_rankone}) it captures the leading
marginal effect of adding $u_x$ on top of the current configuration.

\emph{Validation on small systems.}  For $12$ random systems ($n=6$, $s_0=3$,
$\alpha=0.05$) with a shortlist of $m=6$ random unit vectors and $k=3$, the
reductions $R(P)$ were computed exactly with the Lyapunov solver (grid over the
viscosities in $[0.1,50]$), and greedy was compared with exhaustive search over
all $\binom{6}{3}=20$ triples.

\begin{center}
\begin{tabular}{lcc}
\hline
variant & worst ratio $R_{\mathrm{greedy}}/R_{\mathrm{exhaustive}}$ & range \\
\hline
greedy-exact & $0.983$ & $0.983$--$1.000$ \\
greedy-frozen & $0.923$ & $0.923$--$1.000$ \\
\hline
\end{tabular}
\end{center}

Greedy-exact attains the exhaustive optimum in $8$ of $12$ cases and never
drops below $98.3\%$ of it; greedy-frozen stays above $92.3\%$.  A $k$-step
greedy over the shortlist, even with the one-dimensional marginal-gain
estimator, essentially recovers the exhaustive optimum at cost $O(mk)$ instead
of $\binom{m}{k}$ --- the expected behaviour of a monotone, approximately
submodular objective.

\subsection{Deterministic rank-one marginal gain (greedy-rankone)}
\label{sec:greedy_rankone}

Greedy-rankone is greedy-frozen with the
one-dimensional marginal gain evaluated by the closed-form formula of
Proposition~\ref{prop:rankone_marginal_gain} (stated and proved in
Section~\ref{sec:rankone_formula}): at each
step, for the current $C=U\Gamma U^{\top}$, the frequency scalars $(b,q,d)$ are
computed once per candidate and $\Delta_{C,u_x}(\gamma)$ is maximised over
$\gamma$ on a fixed grid, and the maximiser is added.  Its cost is dominated by the resolvent block-reduction of
Section~\ref{sec:rankone_formula} ($O(Nnk)$ per step plus $O(Nn)$ per
candidate).  Its selection and cost are compared with greedy-exact in
Section~\ref{sec:truss_experiments} (Table~\ref{tab:truss_results}).

\subsection{A trace-free shortcut for strings}
\label{sec:trace_free}

The greedy of Sections~\ref{sec:greedy_exact_frozen} and
\ref{sec:greedy_rankone} still evaluates the trace (or its marginal gain) for
every candidate.  A far cheaper \emph{geometric} shortcut follows from
Proposition~\ref{prop:orthogonal}: the coupling between dampers is exactly the
matrix $U^{\top}\Omega^{-1}U$, so $\Omega^{-1}$-orthogonal dampers act nearly
independently.  Instead of estimating the trace, select from the shortlist the
$k$ candidates that are ``maximally spread'' in the $\Omega^{-1}$ scalar
product
\[
\langle u,v\rangle_{\Omega^{-1}}=u^{\top}\Omega^{-1}v
=\sum_j \frac{u_jv_j}{\omega_j}.
\]
Concretely: for the candidates $x\in S$ normalise the damper vectors,
$s_x=u(x)/\sqrt{u(x)^{\top}\Omega^{-1}u(x)}$, form the Gram matrix
$G_{xy}=s_x^{\top}\Omega^{-1}s_y$ (unit diagonal), and greedily add --- after
the best single damper --- the candidate $x$ minimising the \emph{coherence}
$\max_{y\in P}|G_{xy}|$ with the already selected set $P$.  This never evaluates the trace
.

\emph{Why only for strings.}  The shortcut is reliable only when the candidates
are damper vectors of a vibrating string, with components
$u_i(p)=\sin(i\pi p)$ (up to normalisation).  There
the spectrum is harmonic ($\omega_i=i\pi$) and the anti-nodes of distinct modes
are nearly $\Omega^{-1}$-orthogonal, so ``spread out in $\Omega^{-1}$'' is
equivalent to ``covers complementary modes'' --- the decoupled ideal of
Lemma~\ref{lem:independence} and Proposition~\ref{prop:orthogonal}.  For a
general system (the $2$-D truss of Section~\ref{sec:truss_model}, or arbitrary
candidate vectors) the modal vectors lack this structure and
$\Omega^{-1}$-non-orthogonality no longer tracks the trace coverage, so the
shortcut degrades.  This is confirmed numerically in
Section~\ref{sec:experiments}.

\section{The complete algorithms, implementation, and cost}
\label{sec:algorithms}

Phase~1 is a single shortlist
(Section~\ref{sec:phase1}); its per-mode viscosity is found either on a fixed
grid (the default) or by the interpolation alternative of
Section~\ref{sec:phase1_opt}.  Phase~2 offers three selection strategies ---
greedy-exact, greedy-frozen and greedy-rankone --- and the trace-free shortcut
of Section~\ref{sec:trace_free} is a fourth option that bypasses Phase~2's
trace evaluation but is only reliable for strings.  Algorithm~\ref{alg:shortlist}
describes the shared skeleton (Phase~1 plus a generic greedy Phase~2);
Algorithm~\ref{alg:rankone} is the rank-one specialisation; and
Algorithm~\ref{alg:trace_free} is the trace-free shortcut, which needs no trace
evaluation in Phase~2 at all.

\begin{algorithm}
\caption{Shortlist + greedy damper placement (generic Phase~2)}
\label{alg:shortlist}
\begin{algorithmic}[1]
\Require frequencies $\Omega=\diag(\omega_1,\ldots,\omega_n)$, damping ratio
$\alpha$, traced modes $s_0$, damper budget $k$, number $t$ of positions kept per
mode, and the feasible positions as a list of matrices whose columns are the
damper vectors $u(p)$
\Ensure positions $P$ ($|P|=k$) and viscosities $\Gamma$
\State precompute the frequency quadrature and the diagonal resolvent data
\For{each traced mode $i=1,\dots,s_0$}
  \State for every feasible position $p$, compute the marginal gain
  $\Delta_i(\gamma)$ of Proposition~\ref{prop:rankone_marginal_gain} and its
  optimal reduction $r_i(p)=\max_{\gamma\ge0} \Delta_i(\gamma)$ (grid or
  interpolation, Section~\ref{sec:phase1_opt})
  \State keep the $t$ positions with the largest $r_i(p)$
\EndFor
\State $S\leftarrow$ union of the per-mode top positions
\State enrich $S$: add the top positions by the amplitude score
$\sum_{j\le s_0}|u_j|^2/\omega_j$ (at least $3$, up to $12$, while
$|S|<3s_0$)
\State compactify $S$: merge positions closer than a tolerance $\varepsilon$
\State $S\leftarrow$ the resulting shortlist
\State precompute the general-$k$ Hutchinson precomputation with cutoff
$\omega_{\mathrm{cut}}\ge\omega_{s_0}$
\State $P\leftarrow\emptyset$,\quad $\Gamma\leftarrow(\,)$
\For{$j=1,\dots,k$}
  \For{each $x\in S\setminus P$}
    \State build $U=\bigl[\,u_a\bigr]_{a\in P}\cup u_x$ and the estimator
    $\widehat T_{P\cup\{x\}}(\Gamma)$
    \State $\Delta(x)\leftarrow T(0)-\min_{\Gamma}\widehat T_{P\cup\{x\}}(\Gamma)$
  \EndFor
  \State $x^{\ast}\leftarrow\arg\max_x\Delta(x)$
  \State $P\leftarrow P\cup\{x^{\ast}\}$;\quad set $\Gamma$ to the minimiser on $P$
\EndFor
\State \Return $P$ and $\Gamma$
\end{algorithmic}
\end{algorithm}

\begin{algorithm}
\caption{Shortlist + rank-one greedy}
\label{alg:rankone}
\begin{algorithmic}[1]
\Require frequencies $\Omega$, damping ratio $\alpha$, traced modes $s_0$,
damper budget $k$, number $t$ of positions kept per mode, and the feasible
positions as a list of matrices of damper vectors $u(p)$
\Ensure positions $P$ ($|P|=k$) and viscosities $\Gamma$
\State precompute the frequency quadrature and the diagonal resolvent data
\For{each traced mode $i=1,\dots,s_0$}
  \State for every feasible position $p$, compute $r_i(p)$ from the rank-one
  formula (grid or interpolation, Section~\ref{sec:phase1_opt})
  \State keep the $t$ positions with the largest $r_i(p)$
\EndFor
\State $S\leftarrow$ union of the per-mode top positions
\State enrich $S$: add the top positions by the amplitude score
$\sum_{j\le s_0}|u_j|^2/\omega_j$ (at least $3$, up to $12$, while
$|S|<3s_0$)
\State compactify $S$: merge positions closer than a tolerance $\varepsilon$
\State precompute the frequency quadrature and the diagonal resolvent data of
Section~\ref{sec:greedy_rankone}
\State $P\leftarrow\emptyset$,\quad $\Gamma\leftarrow(\,)$,\quad $C\leftarrow 0$
\For{$j=1,\dots,k$}
  \State assemble the Sherman--Morrison--Woodbury factors of $C=U\Gamma U^{\top}$
  \For{each $x\in S\setminus P$}
    \State compute the frequency scalars $(b,q,d)$ of $u_x$ on top of $C$
    \State $\Delta(x)\leftarrow \max_{\gamma\ge 0}\Delta_{C,u_x}(\gamma)$
          \quad (one-dimensional, via $(b,q,d)$)
  \EndFor
  \State $x^{\ast}\leftarrow\arg\max_x\Delta(x)$,\quad
        $\gamma^{\ast}\leftarrow\arg\max_{\gamma\ge 0}\Delta_{C,u_{x^{\ast}}}(\gamma)$
  \State $P\leftarrow P\cup\{x^{\ast}\}$,\quad
        $\Gamma\leftarrow\Gamma\oplus\gamma^{\ast}$,\quad
        $C\leftarrow C+\gamma^{\ast}u_{x^{\ast}}u_{x^{\ast}}^{\top}$
\EndFor
\State \Return $P$ and $\Gamma$
\end{algorithmic}
\end{algorithm}

\begin{algorithm}
\caption{Shortlist + $\Omega^{-1}$-coherence shortcut (strings only)}
\label{alg:trace_free}
\begin{algorithmic}[1]
\Require frequencies $\Omega$, traced modes $s_0$, damper budget $k$, number
$t$ of positions kept per mode, and the feasible positions as a list of matrices
of damper vectors $u(p)$
\Ensure positions $P$ ($|P|=k$); viscosities $\Gamma$ obtained afterwards
\State build the shortlist $S$ as in Algorithm~\ref{alg:shortlist} (Phase~1,
including the compactification)
\State normalise $s_x\leftarrow u(x)/\sqrt{u(x)^{\top}\Omega^{-1}u(x)}$
for $x\in S$
\State form the Gram matrix $G_{xy}\leftarrow s_x^{\top}\Omega^{-1}s_y$ for
$x,y\in S$
\State $P\leftarrow\{p^{\ast}\}$,\quad $p^{\ast}$ the best single damper in $S$
\While{$|P|<k$}
  \For{each $x\in S\setminus P$}
    \State $\mathrm{score}(x)\leftarrow \max_{y\in P}|G_{xy}|$
  \EndFor
  \State $x^{\ast}\leftarrow\arg\min_x \mathrm{score}(x)$
  \State $P\leftarrow P\cup\{x^{\ast}\}$
\EndWhile
\State \Return $P$ \Comment{then obtain $\Gamma$ by one joint trace minimisation on $P$}
\end{algorithmic}
\end{algorithm}

\subsection{Separation of dependencies, quadrature, and cost}
\label{sec:implementation_details}

\emph{Offline/online split.}  The rank-one formula of
Proposition~\ref{prop:rankone_marginal_gain} separates into an offline part,
independent of the candidate $u$, and an online part, paid once per candidate.
\emph{Offline} (independent of $u$ and of the mode index $i$): the quadrature
nodes and weights, and the resolvent $R(\omega)$ evaluated on the frequency
grid.  \emph{Online} (once per candidate $u$): the two resolvent actions
$v=R(\omega)m$ and $w=R(\omega)^{\top}m$ and the scalars $(b,q,d)$ --- each
$\mathcal{O}(Nn)$ by the block reduction of
Section~\ref{sec:rankone_formula} --- after which the one-dimensional sweep over
$\gamma$ is $\mathcal{O}(N)$ per viscosity and is vectorised over the $s_0$
modes.  The dominant per-position cost is thus the single $\mathcal{O}(Nn)$
block reduction, amortised over the $s_0$ modes and over the $\gamma$ sweep.
For Phase~2 the same formula is evaluated at the current $C$: one
$\mathcal{O}(Nnk)$ factorisation per step, and each candidate scored in
$\mathcal{O}(Nn)$.

\emph{Quadrature for the rank-one formula.}  The frequency integral in
Proposition~\ref{prop:rankone_marginal_gain} is computed on $[0,\infty)$ by a
composite rule designed to
resolve the resonance peaks of the integrand.  Each natural frequency
$\omega_j\le\omega_{\mathrm{cut}}$ is a pole of the integrand at complex
distance $d_j=\alpha\omega_j/2$ from the real axis; around each such pole a
window $[\omega_j-p\,d_j,\omega_j+p\,d_j]$ of half-width $p\,d_j$ ($p=8$) is
placed, and overlapping windows are merged.  Each merged window carries
$n_{\mathrm{peak}}=32$ Gauss--Legendre nodes per contained pole, which captures
the sharp resonance peak.  The smooth \emph{gap} intervals between windows are
integrated with a Gauss--Legendre node count that grows with the distance to the
nearest pole ($n\sim L/d_{\min}$), which captures the tails of the neighbouring
peaks.  The first interval $[0,\omega_1]$ (on which the integrand is finite, since
$R(0)=-A(C)^{-1}$) is refined into
$[0,0.3\omega_1]$, $[0.3\omega_1,0.7\omega_1]$ and $[0.7\omega_1,\omega_1]$.
Finally the tail $[\omega_{\mathrm{end}},\infty)$ (with
$\omega_{\mathrm{end}}$ just past the last resonance window) is handled by
tanh--sinh (double-exponential) quadrature.  The cutoff must satisfy
$\omega_{\mathrm{cut}}\ge\omega_{s_0}$ so that every traced resonance lies in a
window.  The default is the reduced cutoff $\omega_{\mathrm{cut}}=2\,\omega_{s_0}$,
which covers the traced resonances with a factor-two margin and reproduces the
full-spectrum shortlist and the greedy selection exactly while shrinking the
node count $N$ by an order of magnitude ($10295$ nodes at $n=399$ for the full spectrum versus $931$
for $\omega_{\mathrm{cut}}=2\omega_{s_0}$).  The full-spectrum cutoff is available as an opt-in for problems where the tail
beyond $2\omega_{s_0}$ is expected to matter.

For more details on the implementation of this quadrature rule, see \cite{NT2026-hutchinson}.

\emph{Accuracy of the marginal-gain quadrature.}  Both phases integrate the
marginal gain of Proposition~\ref{prop:rankone_marginal_gain} with the same
composite rule, because the marginal-gain integrand is built from the same
resolvent $R(\omega)$ and therefore has poles at the same resonances.  Two
caveats apply.  First, the integrand of
Proposition~\ref{prop:rankone_marginal_gain} involves products
$R(\omega)R(\omega)^*$ (through $b$ and $d$), which are more oscillatory than
$R(\omega)$ alone, so the same node budget yields a slightly lower accuracy than
for the trace itself; in the Phase-1 sweep of Table~\ref{tab:positions} this is
the $0.28\%$ relative error against the exact Lyapunov solver.  Second, and more
importantly, the approximation degrades for large $\gamma$: deep in the
over-damped regime the poles migrate far from the real axis and the peak-window
rule no longer resolves the (now smooth but slowly varying) integrand, so the
marginal gain is inaccurate for $\gamma$ well above the optimal viscosity.
This is harmless for both phases, which maximise $\Delta_{C,u}(\gamma)$ in the
moderate-$\gamma$ regime, but it must be kept in mind if the formula is used for
large viscosities.

\emph{Input representation and shortlist compactification.}  In the
implementation the feasible positions of a general vibrational system are
encoded as the columns of a \emph{list of matrices}: each matrix is an
$(n\times n_j)$ array whose $n_j$ columns are the damper vectors $u(p)$ in the
modal basis, one column per feasible position $p$ (the list accommodates several
families of positions, e.g.\ different damper types, or the two damper
directions of a frame).  Phase~1 ranks the columns of every matrix by $r_i(p)$,
keeps the $t$ best per mode, and takes the union.  Because the top-$t$ positions
of neighbouring modes tend to cluster around the same physical location, the
union is \emph{compactified}: the positions are supplied separately as a list of
coordinate arrays (one per matrix, a $1\times n_j$ or $k\times n_j$ array for a
$k$-dimensional structure), and two columns of the same matrix are merged when
the Euclidean distance of their coordinates, scaled by a user-given factor
$\ell$ (the domain diameter, say), falls below the dimensionless tolerance
$\texttt{cluster\_eps}$; one keeps the best of each group, and columns of
\emph{different} matrices are never merged.  Finally, to guard against an overly
localised shortlist (the polynomial string, for instance, has all its per-mode
reductions peaking in the second half of the interval), Phase~1
\emph{enriches} the union with the top candidates by the cheap amplitude score
$\sum_{j\le s_0}|u_j|^2/\omega_j$ --- always at least $3$, and up to $12$,
while the shortlist has fewer than $3s_0$ columns.

\subsection{The Phase-2 variants and their costs}

Let $N$ be the number of quadrature nodes, $m_{\mathrm H}$ the number of Hutchinson vectors
(used only by the stochastic Phase-2 options), $s_0$ the traced modes, $|S|$ the
shortlist size and $k$ the number of dampers.  Phase~1 is the rank-one
shortlist of Section~\ref{sec:phase1}; the three Phase-2 variants are
summarised in Table~\ref{tab:variants}.

\begin{table}[ht]
\centering
\caption{The three Phase-2 variants (Phase~1 is the rank-one shortlist of
Section~\ref{sec:phase1}), their accuracy, and whether they are stochastic;
their costs are discussed below.}
\label{tab:variants}
\begin{tabular}{lll}
\toprule
Phase-2 variant & accuracy & stochastic?  \\
\midrule
greedy-exact & joint optimum & yes  \\
greedy-frozen & frozen optimum & yes \\
greedy-rankone & frozen optimum & no \\
\bottomrule
\end{tabular}
\end{table}

\emph{Phase 1.}  The shortlist shares one $\mathcal{O}(Nn)$
block reduction per position (the online cost of
Proposition~\ref{prop:rankone_marginal_gain}), amortised over the $s_0$ modes
and over the viscosity sweep.  The grid evaluates $\Delta_i(\gamma)$ on, say,
$25$ viscosities at $\mathcal{O}(N)$ per viscosity; the interpolation
alternative needs only four evaluations plus a small analytic minimisation.
The grid is the more robust of the two and is the default; interpolation is
cheaper but limited by the model \eqref{eq:approx}.

\emph{Phase 2.}  Greedy-exact performs, for each of the $k$ steps and each of
the $|S|$ candidates, a $j$-parameter minimisation of the $k$-damper Hutchinson
estimator, each iteration costing an $\mathcal{O}(Nm_{\mathrm H}k)$ contraction plus a
gradient/Hessian; this is by far the most expensive option (see the timings in
Section~\ref{sec:experiments}).  Greedy-frozen replaces the $j$-parameter
minimisation by a one-dimensional scan (a grid of $g$ viscosities) of the same
estimator, at $\mathcal{O}(Nm_{\mathrm H}k\,g)$ per candidate.  Greedy-rankone, by
contrast, factors the current $C$ once for each step
($\mathcal{O}(Nnk)$) and then scores each candidate with
$\mathcal{O}(Nn)$ for the scalars $(b,q,d)$ and $\mathcal{O}(N\,g)$ for the
one-dimensional scan; on the truss it is about $400\times$ faster than
greedy-exact (Table~\ref{tab:truss_results}), and it needs no random vectors at
all.

\emph{Trace-free shortcut.}  Algorithm~\ref{alg:trace_free} has no trace
evaluation in Phase~2 at all: its cost is one $\Omega^{-1}$-Gram matrix
$\mathcal{O}(|S|^2 n)$ plus an $\mathcal{O}(|S|\,k)$ greedy loop.  It returns only the
positions; the viscosities $\Gamma$ must still be obtained afterwards by a
single joint trace minimisation on the selected set (Section~\ref{sec:trace_free}),
so the shortcut is beneficial when the \emph{selection} is the expensive step
rather than the final viscosity optimisation.  The timings of the shortcut
reported in Section~\ref{sec:experiments} refer to the selection only.

\emph{Positives and negatives.}
\begin{itemize}
\item \textbf{Phase 1 grid}: simple, robust and exact up to quadrature; needs a
fixed viscosity grid (25 points by default).
\item \textbf{Phase 1 interpolation}: cheapest; yields an analytic minimum from
four evaluations.  Accuracy is limited by the rational model \eqref{eq:approx}.
\item \textbf{greedy-exact}: most accurate selection (joint re-optimisation);
by far the most expensive, and it scales badly with $k$.
\item \textbf{greedy-frozen}: cheap and nearly as accurate as greedy-exact; the
marginal gain is a Hutchinson estimate, so its variance can occasionally flip a
near-tie.
\item \textbf{greedy-rankone}: closed-form (no sampling variance), fast, and tracks
greedy-exact; the implementation is more involved (two resolvent solves per
candidate), and the quadrature loses accuracy for very large
$\gamma$ (outside the optimal region).
\item \textbf{trace-free shortcut (strings only)}: no trace evaluation at all,
so it is the cheapest; reliable only for strings
(Section~\ref{sec:trace_free}).
\end{itemize}

\emph{Implementation decisions.}
\begin{itemize}
\item The quadrature cutoff must cover all traced modes,
$\omega_{\mathrm{cut}}\ge\omega_{s_0}$ (the default reduced cutoff
$2\omega_{s_0}$ of the rank-one formula satisfies this, and the $k$-damper
Hutchinson estimator uses the full-spectrum quadrature); otherwise the higher
traced components carry errors of order $100\%$.
\item \emph{Parallelisation.}  The Phase-1 shortlist sweep is embarrassingly
parallel over the positions: the code accepts a job count
(\texttt{n\_jobs} / \texttt{--jobs}) and distributes the positions over
processes with a $\texttt{ProcessPoolExecutor}$.  Each worker rebuilds its own
(small) rank-one precomputation from $\Omega,\alpha,s_0$, and receives only its
own batch of damper vectors, so no large array has to be serialised between
processes; this is the recommended way to use all available CPU cores.
\end{itemize}

\emph{Scaling in $n$ (string).}  To confirm the $\mathcal{O}(Nn)$-per-position
cost we run the standard pipeline (default reduced cutoff) on the uniform
string for increasing $n$, with $s_0=\sqrt n$, $k=3$ dampers and four worker
processes (Table~\ref{tab:scaling_string}).  The quadrature node count $N$
grows only with $s_0$ (the traced resonances), while the shortlist --- the
dominant phase --- grows roughly like $n^{5/2}$ (the number of positions grows
like $n$ and the per-position cost $\mathcal O(Nn)$ like $n^{3/2}$, since $N$
grows roughly like $s_0=\sqrt n$); the greedy is cheap
because the string shortlist is small.

\begin{table}[ht]
\centering
\caption{Standard pipeline (default reduced cutoff) on the uniform string for
increasing $n$, with $s_0=\sqrt n$, $k=3$, four worker processes.}
\label{tab:scaling_string}
\begin{tabular}{cccccc}
\toprule
$n$ & $s_0$ & $N$ & shortlist (s) & greedy (s) & total (s) \\
\midrule
$400$ & $20$ & $931$ & $4.0$ & $0.89$ & $4.9$ \\
$800$ & $28$ & $1215$ & $21.8$ & $3.63$ & $25.4$ \\
$1200$ & $35$ & $1493$ & $64.9$ & $8.03$ & $73.0$ \\
\bottomrule
\end{tabular}
\end{table}

\section{Numerical experiments}
\label{sec:experiments}

All experiments use the rank-one formula of Section~\ref{sec:rankone_formula}
and the greedy methods of Section~\ref{sec:phase2}.  All experiments were run
in Python 3.14.7 with NumPy/SciPy on a 2018 MacBook Pro with 2.3 GHz Intel Core
i5 and with 8 GB RAM.

\subsection{The vibrating string}
\label{sec:string_model}

\emph{Model.}  We consider the transverse vibration of a taut string of length
$L=1$, tension $T=1$ and cross-sectional area $A=1$, with a (possibly
non-constant) linear mass density $\rho(x)>0$, $x\in[0,1]$.  The string is
discretised by the finite element method with $n$ linear elements on the
uniform mesh $0=x_0<\cdots<x_{n+1}=1$; the $n$ interior nodes carry the degrees
of freedom (the endpoints are fixed, $u(0)=u(1)=0$).  The mass and stiffness
matrices are assembled elementwise from
\[
M_{ij}=\int_0^1\rho(x)A\,\varphi_i\varphi_j\,\mathrm dx,\qquad
K_{ij}=\int_0^1 T\,\varphi_i'\varphi_j'\,\mathrm dx,
\]
with $\varphi_i$ the piecewise-linear hat functions.  The natural frequencies
$\omega_i$ and modes are obtained from the generalised eigenproblem
$K\Phi=M\Phi\Omega^2$ with $\Phi^{\top}M\Phi=I$; the modal damper vector of a
point damper at position $p$ is
$u(p)=\Phi^{\top}\hat d(p)$, where $\hat d(p)$ is the FEM shape-function vector
of $p$ (linear interpolation between the two adjacent nodes).  This
finite-element string model is a standard one.

Three density profiles are used.  The \emph{uniform} string has $\rho\equiv1$;
here the continuum eigenmodes are $\sin(i\pi x)$, so the modal damper vector has
components $u_i(p)=\sin(i\pi p)$ (up to normalisation) and the anti-nodes of mode $i$ are exactly
$p=(2j+1)/(2i)$ (Section~\ref{sec:phase1_motivation}).  The \emph{Borg} string
has the smooth, boundary-heavy density
\[
\rho(x)=\frac{(1+\beta)^2}{(1+\beta x)^4},\qquad \beta=2,
\]
which models a string wound so that the mass is concentrated near $x=0$; it was
introduced by Borg in the context of inverse spectral theory.  The
\emph{polynomial} string has $\rho(x)=(1+\beta x)^2$ with $\beta=2$, a mild,
monotone mass increase toward $x=1$.  The Borg and polynomial strings have
non-harmonic spectra and non-sinusoidal modes, which makes them useful
non-trivial tests of the position heuristics.

\emph{Setup.}  Unless stated otherwise we use $n=399$, $\alpha=0.01$,
$s_0=\sqrt n\approx20$ traced modes, an amplitude-enriched shortlist built with
$t=2$ positions per mode (Section~\ref{sec:implementation_details}), and $k=3$
dampers.

\subsection{Results for the string}
\label{sec:string_experiments}

Table~\ref{tab:string_results} compares \texttt{greedy-rankone}
and the $\Omega^{-1}$-coherence trace-free shortcut of
Section~\ref{sec:trace_free} on the three strings; the reported reductions use
jointly re-optimised viscosities.  (The trace-greedy \texttt{greedy-exact}
selects the same positions as \texttt{greedy-rankone} in two of the three
truss instances of Table~\ref{tab:truss_results}, but does not scale to
$n=399$: its per-step $k$-damper Hutchinson re-optimisation costs
$\mathcal{O}(Nmk)$ per Newton iteration, and a single $n=399$ run already
exceeds $15$ minutes on the machine used for testing.)

\begin{table}[ht]
\centering
\caption{Vibrating string ($n=399$, $s_0=20$, $\alpha=0.01$, $k=3$): positions,
optimal reductions and timings of the rank-one greedy and the
$\Omega^{-1}$-coherence shortcut.}
\label{tab:string_results}
\begin{tabular}{llccc}
\toprule
model & method & positions $x$ & reduction & time \\
\midrule
uniform & greedy-rankone & $0.46,0.75,0.25$ & $92.3\%$ & $1.1$ s \\
uniform & coherence (trace-free) & $0.46,0.75,0.25$ & $92.3\%$ & $7$ ms \\
Borg & greedy-rankone & $0.30,0.23,0.77$ & $91.2\%$ & $0.8$ s \\
Borg & coherence (trace-free) & $0.30,0.77,0.49$ & $90.0\%$ & $7$ ms \\
polynomial & greedy-rankone & $0.66,0.22,0.82$ & $92.2\%$ & $0.9$ s \\
polynomial & coherence (trace-free) & $0.66,0.22,0.82$ & $92.5\%$ & $8$ ms \\
\bottomrule
\end{tabular}
\end{table}

Two observations.  First, the amplitude enrichment of
Section~\ref{sec:implementation_details} is what recovers the good positions:
on the polynomial string the greedy places a damper at $0.22$ (in the first
half of the interval, which the per-mode reductions alone miss), which lifts the
reduction from $91.0\%$ (shortlist without enrichment) to $92.2\%$; on the Borg
string the enrichment also improves the result slightly, the third damper
moving to $0.77$.  Second, the $\Omega^{-1}$-coherence
trace-free shortcut of Section~\ref{sec:trace_free} still reproduces the
rank-one greedy's positions essentially exactly on the uniform and polynomial
strings, but on the Borg string it is $1.2$ pp behind
($90.0\%$ versus $91.2\%$); at a $\sim10^2\times$ lower selection cost it
remains a legitimate trace-free substitute on strings.  Finally, a single
optimally-placed damper removes about $81\%$ of the trace over the first
$s_0=20$ modes (Section~\ref{sec:phase1_experiments}); the $k=3$ greedy
improves this to $\approx 91$--$92\%$.

\subsection{Dependence on the number of traced modes}
\label{sec:s0_dependence}

To see how the choice of $s_0$ influences the selected positions we run
\texttt{greedy-rankone} on the Borg and polynomial strings ($n=399$,
$\alpha=0.01$, $k=3$) for $s_0=\sqrt n\approx20$, $2\sqrt n\approx40$ and
$3\sqrt n\approx60$.  To isolate the effect of $s_0$ we keep the candidate set
fixed: for each density we build a single shortlist from the largest value
$s_0=60$ (top-$2$ positions per mode, merged within one node) and run
\texttt{greedy-rankone} on this fixed set for each $s_0$; the reductions are computed with jointly re-optimised
viscosities.

\emph{Borg.}  The enriched shortlist has thirteen candidates, mostly in
$x\in[0.2,0.5]$, on the heavy side of the midpoint, together with two positions near $x=0.8$ added by the
amplitude enrichment.  This is a consequence of the strong density contrast of
the Borg profile $\rho(x)=9/(1+2x)^4$: the mass is concentrated near $x=0$, so
the anti-nodes of the low modes are shifted towards the heavy end
(Remark~\ref{rem:antinode_shift}), and the top-$2$
positions of the $60$ modes bunch into a few tight clusters.
Table~\ref{tab:s0_borg} reports the results.

\begin{table}[ht]
\centering
\caption{Borg string ($n=399$, $\alpha=0.01$, $k=3$), fixed thirteen-candidate
shortlist: greedy-selected positions and reductions for $s_0=20,40,60$.  The positions
are identical across $s_0$; only the reduction changes.}
\label{tab:s0_borg}
\begin{tabular}{lcc}
\toprule
$s_0$ & selected positions $x$ & reduction \\
\midrule
$20$ & $0.30,\,0.23,\,0.80$ & $91.1\%$ \\
$40$ & $0.30,\,0.23,\,0.80$ & $86.8\%$ \\
$60$ & $0.30,\,0.23,\,0.80$ & $83.9\%$ \\
\bottomrule
\end{tabular}
\end{table}

For the Borg string the selected positions are identical for all three values of
$s_0$ ($x=0.30,0.23,0.80$): the positions that best damp the low-frequency
modes also best damp the higher modes, because the trace is dominated by the
low frequencies (weight $\sim 1/\omega_i$).  Only the reduction changes with
$s_0$: the same three dampers remove $91.1\%$, $86.8\%$ and $83.9\%$ of the
trace for $s_0=20,40,60$.

\emph{Polynomial.}  The polynomial profile $\rho(x)=(1+2x)^2$ has a much milder
density variation; its enriched shortlist has twelve candidates, including the
first-half positions $0.17,0.19,0.21$ added by the amplitude enrichment, and the
selected positions are again essentially stable across $s_0$
(Table~\ref{tab:s0_polynomial}).

\begin{table}[ht]
\centering
\caption{Polynomial string ($n=399$, $\alpha=0.01$, $k=3$), fixed
twelve-candidate shortlist: greedy-selected positions and reductions for $s_0=20,40,60$.}
\label{tab:s0_polynomial}
\begin{tabular}{lcc}
\toprule
$s_0$ & selected positions $x$ & reduction \\
\midrule
$20$ & $0.66,\,0.21,\,0.82$ & $92.4\%$ \\
$40$ & $0.67,\,0.17,\,0.82$ & $88.4\%$ \\
$60$ & $0.66,\,0.21,\,0.82$ & $85.7\%$ \\
\bottomrule
\end{tabular}
\end{table}

The positions coincide for $s_0=20$ and $s_0=60$ ($x=0.66,0.21,0.82$) and differ
for $s_0=40$ only in the near-tie $0.21$ versus $0.17$ (both first-half
positions added by the enrichment); all three sets are equivalent for practical
purposes.  The cross-evaluation quantifies how much is lost by using a smaller
$s_0$: the $s_0=20$ positions attain $88.5\%$ and $85.7\%$ on the $s_0=40$ and
$s_0=60$ problems, essentially equal to the greedy reductions $88.4\%$ and
$85.7\%$ obtained for these $s_0$ (for $s_0=40$ even slightly above, so the
greedy selection for $s_0=40$ is not optimal), and
the $s_0=40$ positions attain $85.5\%$ on the $s_0=60$ problem (a loss of
$0.18$ pp).  In both cases the position set is thus insensitive to $s_0$ once
$s_0\ge\sqrt n$; only the reported reduction, normalised by the larger trace
over more modes, decreases with $s_0$.

\subsection{The mass-spring truss}
\label{sec:truss_model}

\begin{figure}[ht]
\centering
\includegraphics[width=0.45\textwidth]{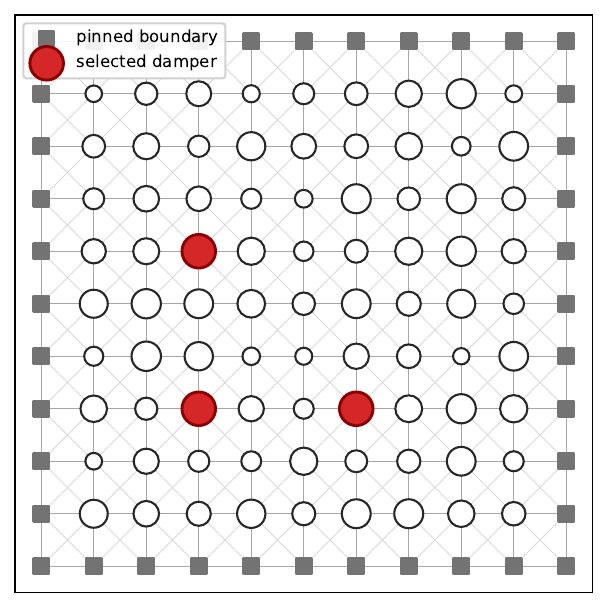}
\caption{An $11\times 11$ mass-spring truss: nodes (circle area $\propto$ mass)
connected by axial (grey) and diagonal (light) springs, boundary pinned
(squares); the three dampers selected by the greedy are highlighted (red).}
\label{fig:truss}
\end{figure}

\emph{Model.}  As a non-string test we use a two-dimensional mass-spring
\emph{truss} (Figure~\ref{fig:truss}): a rectangular $N_x\times N_y$ grid of
point masses, each with two translational degrees of freedom (horizontal and
vertical displacement).  Neighbouring masses are connected by linear springs:
\emph{axial} springs of stiffness $k_{\mathrm{axial}}$ along the grid edges and
\emph{diagonal} springs of stiffness $k_{\mathrm{diag}}$ across each square
(the diagonals triangulate the lattice and make it a truss rather than a
membrane).  The nodal masses are random, and the boundary nodes are \emph{pinned}
(their degrees of freedom are removed), which fixes the rigid-body motions.

Each spring connecting nodes $a,b$ with rest length $\ell$ and unit direction
$\mathbf e=(p_b-p_a)/\ell$ contributes the $4\times4$ element stiffness matrix
$k\bigl[\begin{smallmatrix}\mathbf e\mathbf e^{\top}&-\mathbf e\mathbf e^{\top}\\
-\mathbf e\mathbf e^{\top}&\mathbf e\mathbf e^{\top}\end{smallmatrix}\bigr]$
to the two degrees of freedom of each endpoint; the global stiffness matrix
$K$ is then obtained by summing these element matrices into the entries
corresponding to the degrees of freedom of the two endpoint nodes (standard
finite-element assembly).  The mass matrix $M$ is diagonal
(mass $m_a$ on both degrees of freedom of node $a$).  The natural frequencies
and mass-normalised modes are again obtained from $K\Phi=M\Phi\Omega^2$, and a
pointwise damper acting on a single degree of freedom $d$ has the modal vector
$u=\Phi^{\top}e_d$, i.e.\ the $d$-th row of $\Phi$.

Because the truss has a two-dimensional, non-harmonic spectrum and
non-sinusoidal modes, it is a demanding test for the position heuristics:
the anti-node intuition of the string does not carry over.

\subsection{Results for the truss}
\label{sec:truss_experiments}

We use an $11\times 11$ grid with axial spring stiffness
$k_{\mathrm{axial}}=1$ and diagonal spring stiffness $k_{\mathrm{diag}}=0.6$,
nodal masses drawn uniformly from $[0.5,1.5]$, and the boundary pinned, which
leaves $n=162$ free degrees of freedom (the $9\times9=81$ interior nodes, two
degrees of freedom each).  We take $\alpha=0.01$, $s_0=\sqrt n\approx13$ traced
modes and $k=3$ dampers, with $20$ candidate damper degrees of freedom drawn
uniformly at random from the interior, and build the amplitude-enriched
shortlist with $t=2$ positions per mode and no clustering (the $20$ candidate
DOFs are drawn at random, so there is little to compactify;
Section~\ref{sec:implementation_details}).
Three random instances (seeds
$0,1,2$) are used.  Table~\ref{tab:truss_results} reports, for each instance and
method, the selected positions, the optimal-viscosity reduction (the viscosities
of the selected dampers are re-optimised jointly by Newton's method), and the
wall time.

\begin{table}[ht]
\centering
\caption{Mass-spring truss ($11\times11$ grid, $162$ free DOFs, $\alpha=0.01$,
$s_0=13$, $k=3$): selected damper degrees of freedom, optimal-viscosity
reductions and wall times of \texttt{greedy-exact}, \texttt{greedy-rankone}, and
the $\Omega^{-1}$-coherence shortcut.  Each label ``$ny$'' / ``$nx$'' denotes
the vertical / horizontal displacement degree of freedom of node $n$ (nodes
numbered row by row over the grid).}
\label{tab:truss_results}
\begin{tabular}{llccc}
\toprule
seed & method & dampers (node, dir) & reduction & time \\
\midrule
0 & greedy-exact & $69x,\,36y,\,90y$ & $72.0\%$ & $596$ s \\
0 & greedy-rankone & $69x,\,48y,\,35x$ & $71.6\%$ & $1.4$ s \\
0 & coherence & $69x,\,80y,\,31y$ & $64.6\%$ & $0.7$ ms \\
1 & greedy-exact & $50y,\,63x,\,25x$ & $73.5\%$ & $568$ s \\
1 & greedy-rankone & $50y,\,63x,\,25x$ & $73.2\%$ & $1.4$ s \\
1 & coherence & $50y,\,45x,\,28x$ & $70.7\%$ & $1.1$ ms \\
2 & greedy-exact & $51x,\,62y,\,57x$ & $74.2\%$ & $581$ s \\
2 & greedy-rankone & $51x,\,62y,\,57x$ & $74.7\%$ & $1.5$ s \\
2 & coherence & $51x,\,34x,\,106y$ & $63.7\%$ & $1.3$ ms \\
\bottomrule
\end{tabular}
\end{table}

Since both the nodal masses and the candidate degrees of freedom are drawn at
random, the physical location of each selected damper differs from one instance
to the next.

Three observations follow.  First, \texttt{greedy-rankone} reproduces
\texttt{greedy-exact}'s selection exactly in seeds $1$ and $2$ and shares the
first damper in seed $0$, at a $\sim400\times$ lower cost and with no sampling
variance, so the marginal gain is a reliable replacement for the
trace-greedy on non-string systems.  Second, the $\Omega^{-1}$-coherence
shortcut is off by $2.8$--$10.5$ pp ($64.6\%$, $70.7\%$ and $63.7\%$ versus
$72.0\%$, $73.5\%$ and $74.2\%$): the truss modes are not
anti-node-like, so $\Omega^{-1}$-spreading no longer matches the trace coverage,
which is exactly why the shortcut is recommended only for strings
(Section~\ref{sec:trace_free}).  Third, the reductions ($72$--$75\%$) are
smaller than on the string ($91$--$92\%$): the truss has a richer,
two-dimensional mode structure, and three dampers cannot cover the $s_0=13$
traced modes as effectively as on the string, where each damper is well
localised near the anti-nodes of several low modes.

\subsection{A damped planar frame}
\label{sec:frame}

In this example we consider a two-dimensional \emph{frame}: a rectangular
$N_x\times N_y$ grid of Euler--Bernoulli beam elements (axial plus bending),
each node carrying three degrees of freedom (horizontal displacement, vertical
displacement and rotation).  The element stiffness and consistent mass matrices
(including the rotational inertia) are the standard Euler--Bernoulli ones (see,
e.g., \cite{craig2006fundamentals}), so $M\succ 0$; the bottom row of
nodes is fully fixed, which removes the three rigid-body motions and leaves no
zero-energy mechanism, so the assembled stiffness satisfies $K\succ 0$.  The
base damping is \emph{Rayleigh} damping $C_R=aM+bK$ with $a,b>0$; each element
contributes $C_e=aM_e+bK_e\succeq 0$ (since $M_e\succ0$ and $K_e\succeq0$), so
the assembled $C_R$ is positive definite.  In modal coordinates the base
damping is the diagonal matrix
$D_0=\Phi^{\top}C_R\Phi=aI+b\Omega^{2}$, and the discrete dashpots (point
dampers acting on the translational degrees of freedom of the joints) are
rank-one dampers with $u=\Phi^{\top}e_d$.  The frame therefore fits the setting
of Section~\ref{sec:setting} with the base damping $\alpha\Omega$ replaced by
the general diagonal $D_0$; the rank-one formula of
Proposition~\ref{prop:rankone_marginal_gain} and its block reduction carry over
verbatim, only the diagonal leading part and the undamped trace
$f_i(0)=2/d_i+d_i/(2\omega_i^{2})$ change.

We run the standard pipeline (Phase~1 shortlist plus greedy-rankone) with the
reduced quadrature cutoff, taking $E=1$, $\rho=1$, $A=1$, $I=0.01$,
$a=b=0.005$, unit bay width and story height, and $s_0$ equal to $\sqrt n$
rounded.  The translational dashpot candidates are split into two matrices (one
per direction, $x$ and $y$), each carrying its own coordinate matrix of the
joint positions, so the compactification never merges dampers of different
directions.  Table~\ref{tab:frame} reports the selected dashpots and the
reduction for three configurations, together with the exact Lyapunov
validation.

\begin{table}[ht]
\centering
\caption{Planar frames (Rayleigh damping $a=b=0.005$), standard pipeline with
the reduced cutoff: selected dashpots, rank-one reduction and exact Lyapunov
reduction.  A dashpot is labelled ``column--story--direction'': the column is
L/M/R (left/middle/right), the story is counted from the bottom, and the
direction is x/y (horizontal/vertical).}
\label{tab:frame}
\begin{tabular}{lccclcc}
\toprule
frame & $n$ & $s_0$ & $k$ & dashpots & rank-one & exact \\
\midrule
$1\times4$ bays--stories & $24$ & $5$ & $3$ & L4y, L4x, R1x & $93.3\%$ & $93.4\%$ \\
$2\times4$ bays--stories & $36$ & $6$ & $3$ & L4x, L3y, M1x & $92.0\%$ & $92.0\%$ \\
$2\times5$ bays--stories & $45$ & $7$ & $4$ & L3y, L5x, M1x, R4y & $93.4\%$ & $93.5\%$ \\
\bottomrule
\end{tabular}
\end{table}

The rank-one reduction agrees with the exact Lyapunov solver to within
$0.1$ pp on all three configurations, confirming that the
pipeline is unaffected by the Rayleigh damping and by the richer frame modes;
the reductions ($92$--$93\%$) are close to those of the string.  The dashpots
are placed on the columns --- horizontal dampers on the first and on the top story damping
the sway modes, and vertical dampers on the columns --- and the coordinate-based
compactification (with the per-direction split) keeps the shortlist small.
The whole pipeline (shortlist plus greedy) runs in well under a second per
configuration.

\emph{Scaling of the frame.}  To confirm the scaling of the pipeline we run it
on much larger frames, with $s_0=\sqrt n$ (rounded), $k=3$ dashpots and four
worker processes (Table~\ref{tab:scaling_frame}).  The shortlist sweeps all
$2n/3$ translational dashpot candidates and dominates the cost, which grows
roughly like $n^{5/2}$ (the number of candidates scales with $n$ and the
per-candidate block reduction $\mathcal O(Nn)$ with $n^{3/2}$); the total includes the
(negligible) model build.

\begin{table}[ht]
\centering
\caption{Planar frames (Rayleigh damping), standard pipeline with the default
reduced cutoff, increasing size: $s_0=\sqrt n$, $k=3$, four worker processes.}
\label{tab:scaling_frame}
\begin{tabular}{ccccccc}
\toprule
frame & $n$ & $s_0$ & $k$ & shortlist (s) & greedy (s) & total (s) \\
\midrule
$10\times12$ bays--stories & $396$ & $20$ & $3$ & $4.7$ & $1.2$ & $5.9$ \\
$14\times18$ bays--stories & $810$ & $28$ & $3$ & $33.0$ & $3.6$ & $36.7$ \\
$19\times20$ bays--stories & $1200$ & $35$ & $3$ & $85.4$ & $13.1$ & $98.8$ \\
\bottomrule
\end{tabular}
\end{table}

Comparing with the string of Table~\ref{tab:scaling_string}, the shortlist
timings are of the same order at comparable $n$ (the frame being about
$20$--$50\%$ slower); the greedy timings are now also
comparable, because the coordinate-based compactification (with the
per-direction split) shrinks the frame shortlist to $9$--$19$ candidates,
against $13$--$21$ for the string --- whereas without it the frame shortlist
would be $36$--$62$ candidates, and the greedy would be dominated by the block
reductions of Section~\ref{sec:greedy_rankone}.

\subsection{How far is the greedy from the optimum?}
\label{sec:greedy_accuracy}

We close with two independent checks of how close the greedy solution is to the
true optimum: exhaustive search on small systems, and a direct comparison with
the algorithm of Tamba\v{c}a and Truhar~\cite{TambacaTruhar2026} on the string.

\emph{Exhaustive search on small systems.}  We consider $30$ configurations of
lattice trusses and planar frames with $n=8$ to $24$ modes, $m=6$ to $10$
feasible positions and damper budgets $k=2$ and $k=3$.  For each configuration
the optimum is computed by enumerating all $\binom{m}{k}$ subsets and, for each
subset, optimising the $k$ viscosities over a log-spaced grid refined by a
derivative-free local search, using exact Lyapunov solves; the greedy runs the
standard Phase~1/Phase~2 pipeline.  Across the $30$ configurations the greedy
is always within $2.7$ percentage points of the exhaustive optimum, so a
conservative statement is that the greedy loses at most $3$ pp.  The deficit is
below $1$ pp in $20$ configurations, between $1$ and $2$ pp in $7$, and above
$2$ pp in $3$ --- that is, in about $10\%$ of the configurations; in the
majority of cases the greedy is essentially optimal.

The worst case is a $6\times4$ lattice truss ($n=16$, $m=10$, $k=3$).  The
exhaustive optimum places the three dampers at candidate positions $0$, $6$ and
$9$ (indices into the $m=10$-position candidate set) with viscosities
$[1.30,1.06,1.01]$ and removes $75.9\%$ of the trace, whereas the greedy places
them at $7$, $8$ and $2$ (with the frozen viscosities $[0.96,0.96,0.96]$) and
removes $73.3\%$ --- a $2.66$ pp gap.  The two position sets are disjoint, so
the gap is mainly a position-selection gap (in the larger instance below the
frozen viscosities account for only $0.26$ pp); re-optimising the viscosities
on the greedy set would separate the two contributions exactly.

This worst case appears to be an artefact of the small system size.  Scaling
the $6\times4$ lattice up to a $9\times5$ lattice ($n=42$, $m=10$, $k=3$) shrinks the
gap tenfold, to $0.26$ pp ($54.91\%$ versus $54.66\%$): the greedy now selects
exactly the optimal position set $\{0,5,6\}$, and the remaining $0.26$ pp is
attributable entirely to the frozen viscosities ($[0.96,0.96,0.96]$ versus the
optimised $[1.09,1.22,1.25]$) rather than to the position selection.  In this
instance the gap thus decreases with the system size; a single instance does
not establish a general trend, and the comparison with the
Tamba\v{c}a--Truhar algorithm below shows gaps of up to $1.5$ pp on larger
strings.

\emph{Comparison with Tamba\v{c}a--Truhar.}  On the three vibrating strings
($n=199$, $s_0=20$, $\alpha=0.01$, $k=3$) the greedy of the present paper attains
reductions close to those of the Tamba\v{c}a--Truhar
algorithm~\cite{TambacaTruhar2026}; Table~\ref{tab:tambaca} reports the
reductions (with the greedy viscosities re-optimised by the Hutchinson estimator
and Newton's method, so that no Lyapunov solve is needed) and the gap.  On the
polynomial string the greedy selects $x=[0.655,0.220,0.815]$ and removes
$92.5\%$, while the Tamba\v{c}a--Truhar positions $x=[0.230,0.637,0.901]$ with
viscosities $[3.11,4.64,5.96]$ remove $93.3\%$ --- a $0.8$ pp gap.  The gap is
somewhat larger on the uniform and Borg strings ($1.1$ pp and $1.5$ pp,
respectively), where the greedy selects positions that differ more from the
Tamba\v{c}a--Truhar ones; in all three cases the greedy attains at least
$98.4\%$ of the Tamba\v{c}a--Truhar reduction at a small fraction of its cost.
With the frozen (single-damper-optimal) viscosities the reductions are only
$0.1$--$0.2$ pp lower ($92.4\%$, $91.9\%$ and $91.6\%$), so the joint
re-optimisation is inessential.

\begin{table}[ht]
\centering
\caption{String ($n=199$, $s_0=20$, $\alpha=0.01$, $k=3$): greedy reduction
versus the Tamba\v{c}a--Truhar reduction.}
\label{tab:tambaca}
\begin{tabular}{lccc}
\toprule
density & greedy & Tamba\v{c}a--Truhar & gap \\
\midrule
polynomial & $92.5\%$ & $93.3\%$ & $0.8$ pp \\
uniform & $92.1\%$ & $93.2\%$ & $1.1$ pp \\
Borg & $91.7\%$ & $93.2\%$ & $1.5$ pp \\
\bottomrule
\end{tabular}
\end{table}

Finally, we also tested the mixed-control criterion of \cite{nakic2019mixed},
in which the velocity block of the matrix $Z$ in the Lyapunov equation is
weighted by $\theta\in[0,1]$ ($\theta=0$ corresponding to the position-only
output);
on the strings, the truss and the frame the greedy selects identical positions
for $\theta=0,0.25,0.5,0.75,1$, so the placement is insensitive to this modelling
choice.

\section{Conclusion}
\label{sec:conclusion}

We have presented a shortlist-and-greedy algorithm for the simultaneous optimization of
damper positions and viscosities in vibrational systems. Both phases rest on the same
closed-form rank-one marginal gain formula of Proposition 4.2, which gives the marginal reduction
of the Lyapunov trace under a rank-one damping update without ever forming or solving a full Lyapunov equation.

Phase 1 reduces a large set of feasible positions to a compact shortlist by ranking each candidate
through its per-mode single-damper reduction and enriching the result with positions of large weighted mode amplitude.
Phase 2 selects the required dampers greedily; the approximation quality is supported by the numerically observed near-submodularity of the optimized reduction, and the greedy-rankone variant — which evaluates the marginal gain in closed form — reproduces the selections of the far more expensive greedy-exact in two of three truss instances (and its first damper in the third) at roughly 400 times lower cost and without sampling variance. For strings, the trace-free coherence shortcut reduces the selection cost by a further two orders of magnitude.

Experiments on vibrating strings, a mass–spring truss, and a planar frame with Rayleigh damping show that the pipeline attains reductions within 3 percentage points of exhaustive optimization on the small systems where the latter is feasible, and within 1.5 percentage points of the Tambača–Truhar algorithm~\cite{TambacaTruhar2026} at a small fraction of its cost. The viscosities computed one damper at a time by the greedy are already close to optimal in the multi-damper setting (joint re-optimization gains only 0.1--0.3 percentage points), making joint re-optimization unnecessary. The approach extends naturally to any criterion admitting an analogous rank-one marginal gain formula, such as the mixed-control setting of~\cite{nakic2019mixed}.


\section*{Acknowledgments}
Both authors were partially partially supported by the Croatian Science Foundation
under the project \emph{Optimal control and model reduction for evolution
and data driven problems} (Conduction; Grant No.\ HRZZ-IP-2022-10-5191) and 
Ninoslav Truhar was partially supported by the European union-NextGenerationEU, grant no.\
581-UNIOS-55, OpHoMat.

\bibliography{RefernceGreedy,RefernceGreedy_additions}
\bibliographystyle{plain}

\end{document}